\documentclass[reqno]{amsart}
\usepackage[top=1.1in, bottom=1in, left=1in, right=1in]{geometry}
\usepackage{amsfonts}
\usepackage{amssymb}
\usepackage{amsthm}
\usepackage{amsmath}
\usepackage{mathrsfs}
\usepackage{color}
\usepackage{enumerate}
\usepackage[numbers,sort&compress]{natbib}
\usepackage{pdfsync}
\usepackage{esint}
\usepackage{graphicx}
\usepackage{float}
\usepackage{caption}
\usepackage{subfigure}
\allowdisplaybreaks

\usepackage{tikz} % Use TikZ for drawing
\usetikzlibrary{calc}
\usetikzlibrary{intersections}
\usetikzlibrary{patterns}
\usepackage[colorlinks,
            linkcolor=blue,
            anchorcolor=blue,
            citecolor=blue,
            ]{hyperref}
\makeatother

\numberwithin{equation}{section}

\newtheorem{theorem}{Theorem}[section]
\newtheorem{definition}[theorem]{Definition}

\newtheorem{lemma}[theorem]{Lemma}
\newtheorem{remark}[theorem]{Remark}

\newtheorem{proposition}[theorem]{Proposition}

\numberwithin{equation}{section}

\newcommand*{\Id}{\ensuremath{\mathrm{Id}}}
\newcommand*{\supp}{\ensuremath{\mathrm{supp\,}}}

\newcommand{\T}{{\mathbb{T}}}

\newcommand{\rrq}{R_q}

\newcommand{\p}{\partial}

\renewcommand{\div}{{\mathrm{div}}}

\renewcommand{\rq}{{\rho_q}}
\newcommand{\rqq}{{\rho_{q+1}}}
\newcommand{\m}{{m_q}}

\renewcommand{\d}{d}

\newcommand{\norm}[1]{\lVert#1\rVert}

\newcommand{\la}{\lambda_q}
\newcommand{\laq}{\lambda_{q+1}}

\newcommand{\thq}{z_{q+1}}
\newcommand{\mq}{m_{q+1}}

\newcommand{\rs}{r}%注意修改
\newcommand{\Hs}{\dot{H}_x^{-s}}

\newcommand{\lbb}{\overline{\lambda}}

\def\lbb{\lambda}

\def\9{{\infty}}
\def\ve{{\varepsilon}}

\def\bbr{{\mathbb{R}}}

\def\({\left(}
\def\){\right)}				

\begin{document}
	
\title[Non-uniqueness for compressible Navier-Stokes equations] {On the sharp $L^2$ threshold and non-uniqueness in subcritical Besov spaces for the 1-D compressible Navier-Stokes equations}

\author[H. B. Li]{Haobin Li}
\address{School of Mathematical Sciences, Fudan University, China.}
\email[Haobin Li]{hbli25@m.fudan.edu.cn}

\author[P. Qu]{Peng Qu}
\address{School of Mathematical Sciences $\&$ Shanghai Key Laboratory for Contemporary Applied Mathematics, Fudan University, China.}
\email[Peng Qu]{pqu@fudan.edu.cn}

\author[M. X. Zhang]{Mingxin Zhang$^*$}
\address{School of Mathematical Sciences, Fudan University, China.}
\email[Mingxin Zhang]{mxzhang24@m.fudan.edu.cn}
\thanks{$^*$ Corresponding author. E-mails: mxzhang24@m.fudan.edu.cn}



% $^*$ Corresponding author. E-mails: mxzhang24@m.fudan.edu.cn

% \begin{abstract}
% We prove the non-uniqueness of weak solutions $
% (\rho,m)\in C\bigl([0,T];C^\alpha(\mathbb T)\bigr)
%  \times C\bigl([0,T];B^{-\theta}_{\infty,1}(\mathbb T)\bigr) 
%  \cap C\bigl([0,T];L^{2-}_x(\mathbb T)\bigr)
% $ to the one-dimensional compressible Navier–Stokes equations in subcritical Besov spaces with $0<\alpha,\theta<1$ . By employing Littlewood–Paley theory and an singular convex integration scheme, we construct non-unique weak solutions. The main novelty of our proof lies in overcoming the relative rigidity induced by the pressure in the compressible Navier–Stokes equations, as well as the lack of degrees of freedom caused by the low dimension.

% We also prove that weak solutions $
% (\rho,m)\in C\bigl([0,T]\times\mathbb T\bigr)
%  \times C\bigl([0,T];L^2(\mathbb T)\bigr)
% $ automatically reach higher regularity, and then, using energy estimates and Lagrangian coordinates, we prove the local uniqueness to the one-dimensional compressible Navier–Stokes equations (with the density strictly bounded away from vacuum).

% To the best of our knowledge, this is the first non-uniqueness result for weak solutions to the compressible Navier–Stokes equations with classical viscosity, and, we also reveals the sharp $L^2$ threshold for the one-dimensional compressible Navier-Stokes equations.
% \end{abstract}

\begin{abstract}
We prove the non-uniqueness of weak solutions $
(\rho,m)\in C\bigl([0,T];C^\alpha(\mathbb T)\bigr)
 \times C\bigl([0,T];B^{-\theta}_{\infty,1}(\mathbb T)\bigr) 
 \cap C\bigl([0,T];L^{2-\zeta}_x(\mathbb T)\bigr)
$ to the one-dimensional compressible Navier–Stokes equations in subcritical Besov spaces with $0<\alpha,\theta, \zeta<1$ . By employing Littlewood–Paley theory and a singular convex integration scheme, we construct non-unique weak solutions. The main novelty of our proof lies in overcoming the relative rigidity induced by the pressure in the compressible Navier–Stokes equations, as well as the lack of degrees of freedom caused by the low dimension. This is the first non-uniqueness result for weak solutions to the 1D compressible Navier–Stokes equations and with classical viscosity.

We also prove that weak solutions $
(\rho,m)\in C\bigl([0,T]\times\mathbb T\bigr)
 \times C\bigl([0,T];L^2(\mathbb T)\bigr)
$ automatically reach higher regularity, and then, using energy estimates and Lagrangian coordinates, we prove the local uniqueness to the one-dimensional compressible Navier–Stokes equations, with the density strictly bounded away from vacuum, which reveals the sharp $L^2$ threshold for the one-dimensional compressible Navier-Stokes equations.
\end{abstract}
\maketitle
% \tableofcontents
% {
% \tableofcontents
% }

\section{Introduction and main results}    \label{Sec-Intro}

\subsection{Background} \label{Subsec-intro}

We consider the
one-dimensional isentropic compressible Navier-Stokes equations (CNS for short) on the torus $\T:=\mathbb{R}/(2\pi\mathbb{Z})$,
\begin{equation}
\begin{cases}
    \partial_t \rho + \partial_x (\rho u) = 0, \\
    \partial_t (\rho u) + \partial_x (\rho u^2)
    + \partial_x p(\rho)
    = \partial_{xx} u .
\end{cases}
\label{eq:1d-compressible-NS-constant-viscosity}
\end{equation}
where $\rho:[0,T]\times \T\to (0,\infty)$
and $u: [0,T]\times \T \to \bbr$ are the mass density and velocity of fluid, respectively. The pressure
$p(\rho)$ is a function of density.
In the present work, we assume that $p(\rho)$ is smooth with respect $\rho$ and satisfies
the monotonicity assumptions  $p(\rho)>0,\ p'(\rho)>0$ and $p''(\rho)\geq 0$  for $\rho>0$,
one typical example is the polytropic case $p(\rho)=A \rho^\gamma$,
where $A>0$ and $\gamma>1$.

Furthermore, according to \cite{Danchin_SIAMJMathAnal_2026}, we note that one-dimensional CNS \eqref{eq:1d-compressible-NS-constant-viscosity} are invariant up to a change pf $p(\rho)$ under the scaling
\[
\rho_\lambda(t,x)=\rho(\lambda^2t,\lambda x),
\qquad
u_\lambda(t,x)=\lambda u(\lambda^2t,\lambda x).
\]
Since homogeneous Besov norms satisfy
\[
\|\varpi(\lambda\cdot)\|_{\dot B^s_{p,1}(\mathbb T)}
\simeq
\lambda^{s-\frac1p}\|\varpi\|_{\dot B^s_{p,1}(\mathbb T)},
\]
the scale-invariant initial-data spaces are
\[
\rho_0-\bar\rho\in\dot B^{\frac1p}_{p,1}(\mathbb T),
\qquad
u_0\in\dot B^{-1+\frac1p}_{p,1}(\mathbb T).
\]
% Furthermore, according to \cite{Danchin_SIAMJMathAnal_2026}, we note that one-dimensional CNS \eqref{eq:1d-compressible-NS-constant-viscosity} are invariant under the scaling
% \[
% \rho_\lambda(t,x)=\rho(\lambda^2t,\lambda x),
% \qquad
% u_\lambda(t,x)=\lambda u(\lambda^2t,\lambda x).
% \]
% Since homogeneous Besov norms satisfy
% \[
% \|\varpi(\lambda\cdot)\|_{\dot B^s_{p,1}(\mathbb T)}
% \simeq
% \lambda^{s-\frac1p}\|\varpi\|_{\dot B^s_{p,1}(\mathbb T)},
% \]
% the scale-invariant initial-data spaces are
% \[
% \rho_0-\bar\rho\in\dot B^{\frac1p}_{p,1}(\mathbb T),
% \qquad
% u_0\in\dot B^{-1+\frac1p}_{p,1}(\mathbb T).
% \]

Classical one-dimensional theory for CNS began with Kanel'\ \cite{Kanel_DifferUravn_1968}
and the global viscous-gas result of Kazhikhov--Shelukhin
\cite{Kazhikhov_Shelukhin_JApplMathMech_1977}. And Matsumura--Nishida
\cite{Matsumura_Nishida_JMathKyotoUniv_1980} established global small-data theory for
viscous heat-conductive gas. Furthermore, Hoff \cite{Hoff_JDifferEqu_1995,Hoff_siam_1996} developed the rough-data theory. On the existence
results to multidimensional Navier-Stokes equations, Lions \cite{Lions_OUP_1998} established the finite-energy weak-solution framework, and then refined by Feireisl--Novotn\'y--Petzeltov\'a
\cite{Feireisl_Novotny_Petzeltova_JMathFluidMech_2001}. Subsequently, the global well-posedness to strong solutions were extensively studied. Danchin \cite{Danchin_InventMath_2000} established a
complementary strong solution approach near equilibrium. And for one-dimensional flows, Mellet--Vasseur \cite{Mellet_Vasseur_SIAMJMathAnal_2008}, Jiu--Xin
\cite{Jiu_Xin_KinetRelatModels_2008} and Li
\cite{Li_SIAMJMathAnal_2019} developed global results under distinct assumptions on
viscosity, heat conduction, vacuum, and initial regularity. For the full compressible one-dimensional system with vacuum,
Wen--Zhu \cite{WenZhu_siam_2013} established global well-posedness of classical solutions with large initial data
under suitable assumptions on the initial data and heat conductivity.
And Li \cite{Li_nonlinearity_2020} established global well-posedness for the
initial-boundary value problem with positive constant viscosity
and zero heat conductivity with initial vacuum. Additionally, for isentropic case, see \cite{WenYao_jmaa_2009,DingWenZhu_jde_2011,WenZhang_siam_2025} for more details. In the case of rough-data,  Chen--Ha--Hu--Nguyen \cite{Chen_Ha_Hu_Nguyen_JMathPuresAppl_2023}
and Chen--Hu--Nguyen \cite{Chen_Hu_Nguyen_CalcVarPDE_2024} obtain the global and
local well-posedness, respectively. Very recently, Danchin \cite{Danchin_SIAMJMathAnal_2026} proves the local critical Besov well-posedness and a
small-data global theory for the one-dimensional barotropic system, with decay and a
high-viscosity limit. And for fractional dissipation, Liang--Luo--Yin
\cite{Liang_Luo_Yin_arXiv_2026} established global small-data
solutions and optimal decay rates in critical Besov spaces,
with uniqueness for $1/2\leq\beta<3/4$. Moreover, Li--Lu--Shang \cite{Li_Lu_Shang_arXiv_2026} prove a conditional global strong-solution result for
the full system with vacuum and temperature-dependent transport coefficients. In addition, there has also been much progress concerning viscous shock waves, rarefaction waves including their asymptotic behavior, nonlinear stability, and the vanishing viscosity limit, see for \cite{Matsumura_Nishida_JMathKyotoUniv_1980,Matsumura_Nishihara_JapanJApplMath_1985,Matsumura_Nishihara_JapanJApplMath_1986,Liu_Xin_CommMathPhys_1988,Xin_CommPureApplMath_1993}.

For a long time, most results on hydrodynamics equations focused on the well-posedness theory (the rigidity theory). This is because that effective methods for ill-posedness theory (the flexibility theory) were relatively lacking, with early results such as Scheffer \cite{Scheffer_JGeomAnal_1993} and Shnirelman \cite{Shnirelman_CommPureApplMath_1997} for Euler equations. In the pioneering works \cite{DeLellis_Szekelyhidi_AnnMath_2009,DeLellis_Szekelyhidi_InventMath_2013}, De Lellis and Sz\'ekelyhidi introduced the convex integration method and reinterpreted the Euler equations as a differential inclusion \cite{DeLellis_Szekelyhidi_AnnMath_2009} and constructed a continuous dissipative solution \cite{DeLellis_Szekelyhidi_InventMath_2013}. The flexibility theory of the Euler equations was studied in greater depth, the most notably with the advances on the Onsager's Conjecture \cite{Buckmaster_DeLellis_Isett_Szekelyhidi_AnnMath_2015,Isett_AnnMath_2018,Buckmaster_DeLellis_Szekelyhidi_Vicol_CommPureApplMath_2019}.

Although very significant breakthroughs have been made in the flexibility theory of the Euler equations, the convex integration method still cannot be directly applied to the study of viscous fluids (such as the Navier-Stokes equations) owing to the dissipative effect of viscosity. It was not until Buckmaster and Vicol introduced the intermittent convex integration scheme in their groundbreaking work \cite{Buckmaster_Vicol_AnnMath_2019}, that the non-uniqueness of non--Leray--Hopf weak solutions was successfully proved. Furthermore, Cheskidov--Luo \cite{Cheskidov_Luo_InventMath_2022,Cheskidov_Luo_AnnPDE_2023} improved the intermittent convex integration scheme into one with spatio-temporal intermittency, thereby proving the sharp non-uniqueness for the weak solutions to the Navier-Stokes equations. This convex integration scheme has been widely applied to the flexibility theory of many viscous fluids (such dissipative MHD, surface quasi-geostrophic flow, and elastodynamics) \cite{Beekie_Buckmaster_Vicol_AnnPDE_2020,Faraco_Lindberg_Szekelyhidi_ArchRationMechAnal_2021,Li_Zeng_Zhang_JMathPuresAppl_2022,Buckmaster_Shkoller_Vicol_CommPureApplMath_2019,Chen_Liu_JDifferEqu_2022}.

In order to further investigate the flexibility theory of partial differential equations, the study of steady viscous systems is likewise crucial. However, because steady viscous systems display stronger rigidity in standard energy settings (such as $C_tL^2_x$), one needs to construct more singular weak solutions for which the  nonlinear terms still make sense.  For stationary Navier--Stokes equations, Luo \cite{Luo_ArchRationMechAnal_2019}
constructed nontrivial finite-energy weak solutions in $d\geq 4$, while Lemari\'e-Rieusset \cite{LemarieRieusset_arXiv_2024} obtained non-$L^2$ steady solutions using frequency-sparse constructions in $d=2$. Moreover, Ashkarian--Bhargava--Gismondi--Novack \cite{Ashkarian_Bhargava_Gismondi_Novack_arXiv_2025} used intermittency to reach
$\bigcap_{\varepsilon>0}(L^{2-\varepsilon}\cap\dot H^{-\varepsilon})$.
Related stationary singular solutions were constructed for dissipative SQG
\cite{Gismondi_Radu_arXiv_2025}. More recently, Cheskidov--Hou \cite{Cheskidov_Hou_arXiv_2026} obtained
stationary singular Navier--Stokes solutions in negative-index Besov spaces and
used them to demonstrate failure of unconditional uniqueness for mild solutions. Fujii \cite{Fujii_arXiv_2026} studied nonuniqueness in scaling-critical
spaces through a distinct stationary-flow mechanism.
At the three-dimensional finite-energy endpoint, Zhao \cite{Zhao_arXiv_2026} constructed compactly
supported stationary $L^2$ solutions using logarithmic Mikado profiles, also
obtaining a periodic version. For coupled viscous fluids,
Qu--Zhang \cite{Qu_Zhang_arXiv_2026} constructed stationary fractional MHD solutions in negative-index Besov spaces, defining their quadratic terms through convergent paraproduct sums.

Owing to the compressibility, applications of convex integration to compressible fluids remain relatively limited, and the main results are concentrated on the compressible Euler equations \cite{Chiodaroli_JHyperbolDifferEqu_2014,Chiodaroli_DeLellis_Kreml_CommPureApplMath_2015,Chiodaroli_Kreml_Macha_Schwarzacher_TransAMS_2021,Chen_Vasseur_Yu_AdvMath_2021} and other inviscid systems (such as heat-conducting Euler flows, Korteweg--Poisson systems, source terms,
compressible ideal MHD, two-fluid models, and Euler--Maxwell) \cite{Chiodaroli_Feireisl_Kreml_AnnInstHPoincareC_2015,Donatelli_Feireisl_Marcati_CommPDE_2015,Luo_Xie_Xin_AdvMath_2016,Klingenberg_Markfelder_HyperbolicProblems_2020,Li_Zatorska_JDifferEqu_2021,Mao_Qu_CalcVarPDE_2024}.

Even more scarce is the non-uniqueness for the compressible viscous fluids due to the relative rigidity of pressure $\partial_xp(\rho)$ (or $\nabla P(\rho)$) and dissipative $-\partial_{xx}u$ (or $-\Delta u$) must be taken into account simultaneously. Currently, only Li--Qu--Zeng-Zhang \cite{Li_Qu_Zeng_Zhang_SIAMJMathAnal_2026} and Li--Qu \cite{Li_Qu_arXiv_2026} provided the non-uniqueness via $L^p_tL^{\infty}_x$ with $p<2$ to the hypo-dissipative CNS and MHD equations respectively. Very recently, for the compressible Oldroyd-type model, Li--Qu--Zeng-Zhang \cite{Li_Qu_Zeng_Zhang_arXiv_2026} obtained non-uniqueness with classical viscosity and hyper-viscosity beyond the Lions exponent. However, to the best of our knowledge, no result has yet been obtained concerning the non-uniqueness of weak solutions to the CNS with classical viscosity.

\subsection{Main results} \label{Subsec-Main}
In this section, we aim to present our results to the uniqueness and non-uniqueness problem for the compressible Navier-Stokes equations. 

To begin with, let us formulate the precisely the definition of the weak solutions  in the distributional sense.

\begin{definition}[Weak solutions away from vacuum]
\label{Def-Weak-Sol-2}
Let $0<T<\infty$. Given initial data
\[
0<\varrho_0\in C(\mathbb T),
\qquad
\mathfrak{u}_0\in L^2(\mathbb{T}),
\]
and let
\[
\mathfrak{m}_0:=\varrho_0\mathfrak{u}_0.
\]
We say that
$$
(\varrho,\mathfrak{m})\in C\bigl([0,T]\times\mathbb{T}\bigr)
 \times C\bigl([0,T];L^2(\mathbb T)\bigr)
$$
is a weak solution to the 1D CNS \eqref{eq:1d-compressible-NS-constant-viscosity} if the following
conditions hold:
\begin{itemize}

\item $\varrho > 0$ a.e. in $[0,T]\times\mathbb T$, and
\begin{align}
\int_{\mathbb T}\varrho_0(x)\varphi(0,x)\,dx
=
-\int_0^T\int_{\mathbb T}
\left(
\varrho\,\partial_t\varphi
+
\mathfrak{m}\,\partial_x\varphi
\right)
\,dx\,dt
\label{weak-continuity}
\end{align}
for every
\[
\varphi\in C_0^\infty([0,T)\times\mathbb T).
\]

\item $\mathfrak{m}:=\varrho\mathfrak{u}$, and
\begin{align}
\int_{\mathbb T}\mathfrak{m}_0(x)\varphi(0,x)\,dx
=
-\int_0^T\int_{\mathbb T}
\Bigg(
&\mathfrak{m}\,\partial_t\varphi
+
\frac{\mathfrak{m}^2}{\varrho}\,\partial_x\varphi
+
p(\varrho)\,\partial_x\varphi
-
\frac{\mathfrak{m}}{\varrho}\,\partial_{xx}\varphi
\Bigg)
\,dx\,dt
\label{weak-momentum}
\end{align}
for every
\[
\varphi\in C_0^\infty([0,T)\times\mathbb T).
\]

\end{itemize}

\end{definition}

The uniqueness of weak solutions for one-dimensional CNS equations \eqref{eq:1d-compressible-NS-constant-viscosity} is summarized in the following Theorem \ref{thm-unique-CNS}.
\begin{theorem}[Uniqueness for 1-D CNS]\label{thm-unique-CNS}
    For any initial datum $(\varrho_0,\mathfrak{m}_0)$ satisfying
\begin{equation}\label{initial_unique}
    \begin{aligned}
& \varrho_0\in C(\mathbb{T}),\quad 0<C_1\leq\varrho_0\leq C_2<\infty,\\
&\mathfrak{m}_0:=\varrho_0\mathfrak{u}_0\in L^2(\mathbb{T}).
\end{aligned}
\end{equation}
If the weak solution $(\varrho,\mathfrak{m})$ defined as in Definition \ref{Def-Weak-Sol-2} to the 1-D CNS \eqref{eq:1d-compressible-NS-constant-viscosity} exists, then it is unique, and satisfies:
\begin{equation}\label{regular_unique}
  \mathfrak{u}:=\varrho^{-1}\mathfrak{m}\in C\left([0,T];L^2(\mathbb{T})\right)\cap L^2\left(0,T;H^1(\mathbb{T})\right).
\end{equation}
\end{theorem}

In order to define weak solutions in spaces with even weaker regularity or integrability, we need to recall the basic tool of Littlewood--Paley decomposition.
For any distribution $u\in\mathscr{D}'(\mathbb{T})$, we denote by
$\widehat{u}$ its Fourier transform, which is defined by
\[
    \widehat{u}(\xi)
    :=
    \left\langle
        u,e^{-2\pi i \xi x}
    \right\rangle,
    \qquad \xi\in\mathbb{Z},
\]
where $\langle\cdot,\cdot\rangle$ denotes the duality pairing between
distributions and smooth periodic functions. Let $\chi\in C_c^\infty(\mathbb{R})$ be an even function supported in
$[-1,1]$ and satisfying
\[
    \chi\equiv1
    \qquad\text{ on } [-9/10,9/10].
\]
For each dyadic integer $K\geq1$, we define the Littlewood--Paley
projection $P_{\leq K}$ by
\begin{align}
    P_{\leq K}u(x)
    :=
    \sum_{\xi\in\mathbb{Z}}
    \chi(\xi/K)\widehat{u}(\xi)e^{2\pi i \xi x}.
    \label{Pkoper1}
\end{align}
So we can define
\begin{align}
    P_{>K}
    :=
    \operatorname{Id}-P_{\leq K},
    \quad
    P_1:=P_{\leq1},
    \quad
    P_K
    :=
    P_{\leq K}-P_{\leq K/2},
    \quad K\geq2.
    \label{Pkoper2}
\end{align}

Since the singular weak solutions considered in this paper have low regularity, we need to define the
nonlinear products in negative Sobolev spaces. 
Therefore, we recall the homogeneous Sobolev space
$\Hs$ equipped with the norm
\[
    \|u\|_{\Hs}
    :=
    \left(
        \sum_{\xi\in\mathbb{Z}\setminus 0}
        |\xi|^{-2s}|\widehat{u}(\xi)|^2
    \right)^{1/2}.
\]
We define 
\begin{equation}
    \label{e:u*v}
    u \cdot v := \sum_{\tau_1, \tau_2} P_{\tau_1} u \cdot P_{\tau_2} v \quad \text{ in } C_t\Hs, 
\end{equation}
 where $u,v \in C([0,T];\mathscr{D}'(\mathbb{T})$), $ s>0$, $\tau_i\ (i=1,2)$ are dyadic integers and $\displaystyle\sum_{\tau_1, \tau_2}$ denotes summation among all dyadic integer pairs.
 If 
 \begin{equation}
    \label{e:u*u}
    \sum_{\tau_1, \tau_2}\| P_{\tau_1} u \cdot P_{\tau_2} u \| _{C_t\Hs }< \infty,
\end{equation}
we can say that $u \cdot u$ makes sense as a product in $C_t\Hs$.

Now, we can define the singular weak solutions.

\begin{definition}[Sigular weak solutions]
\label{Def-Weak-Sol}
Let $0<T<\infty$, $\alpha$, $\theta \in (0,1)$. Given initial data
\[
\rho_0\in C^\alpha(\mathbb T),\qquad
\rho_0>0,
\qquad
u_0\in B_{\infty,1}^{-\theta}(\mathbb T),
\]
and let
\[
m_0:=\rho_0u_0.
\]
We say that
$
(\rho,m)\in C\bigl([0,T];C^\alpha(\mathbb T)\bigr)
 \times C\bigl([0,T];B^{-\theta}_{\infty,1}(\mathbb T)\bigr)
$
is a singular weak solution to \eqref{eq:1d-compressible-NS-constant-viscosity} if the following
conditions hold:
\begin{itemize}

\item There exist $s>0$, such that $\rho^{-1} m^2$ makes sense in $C([0,T];\Hs(\mathbb T))$. 

\item $\rho > 0$ a.e. in $[0,T]\times\mathbb T$, and
\begin{align}
\int_{\mathbb T}\rho_0(x)\varphi(0,x)\,dx
=
-\int_0^T
\left\langle
\rho (t,\cdot),
\partial_t \varphi(t,\cdot)
\right\rangle_x\,dt
-
\int_0^T
\left\langle
m (t,\cdot),
\partial_x \varphi(t,\cdot)
\right\rangle_x\,dt
\label{weak-continuity}
\end{align}
for every
\[
\varphi\in C_0^\infty([0,T)\times\mathbb T).
\]

\item For every
\[
\varphi\in C_0^\infty([0,T)\times\mathbb T),
\]
it holds that
\begin{align}
\int_{\mathbb T} m_0(x)\varphi(0,x)\,dx
&+
\int_0^T
\left\langle
m(t,\cdot),
\partial_t\varphi(t,\cdot)
\right\rangle_x\,dt
+
\int_0^T
\left\langle
\rho^{-1}m^2(t,\cdot),
\partial_x\varphi(t,\cdot)
\right\rangle_x\,dt
\notag\\
&+
\int_0^T
\left\langle
p(\rho)(t,\cdot),
\partial_x\varphi(t,\cdot)
\right\rangle_x\,dt
-
\int_0^T
\left\langle
\rho^{-1}m(t,\cdot),
\partial_{xx}\varphi(t,\cdot)
\right\rangle_x\,dt
=0.
\label{weak-momentum}
\end{align}
where $\langle\cdot,\cdot\rangle$ denotes the dual pairing
between distributions and smooth test functions on
$\mathbb T$.

\end{itemize}

\end{definition}

Here, we state the main theorem that shows we construct infinitely many singular weak solutions. 
\begin{theorem} [Non-uniqueness for 1-D CNS] \label{Thm-Nonuniq-CNS}
Given $0<\theta\leq\alpha<1$ and for  any $ 0<\zeta<1$, there exist some $\rho_0 \in C^{\alpha}(\T)$, $\rho_0> 0$,
and $m_0 \in B_{\infty,1}^{-\theta}(\mathbb{T})$, such that there exist infinitely many singular weak solutions which are defined as in Definition \ref{Def-Weak-Sol} satisfying 
$$
(\rho,m)\in C\bigl([0,T];C^\alpha(\mathbb T)\bigr)
 \times C\bigl([0,T];B^{-\theta}_{\infty,1}(\mathbb T)\bigr)
 \cap C\bigl([0,T];L^{2-\zeta}_x(\mathbb T)\bigr)
$$
	to the 1-D CNS \eqref{eq:1d-compressible-NS-constant-viscosity}
	with the same initial datum $(\rho_0, m_0)$.
\end{theorem}
\begin{remark}
    It is easy to find that our non-uniqueness result can be adapted to every higher dimension by a simple constant extension on all but one spatial directions. 
\end{remark}

\paragraph{\bf Comment}
Let us present some comments on the main results below.

(i)\textbf{Non-uniqueness for CNS with classical viscosity.}
To the best of our knowledge, this is the first non-uniqueness result for the compressible Navier–Stokes equations with classical viscosity.

Recently, \cite{Li_Qu_Zeng_Zhang_arXiv_2026} proved the non-uniqueness of weak solutions for compressible hyper-viscous Oldroyd-type model with a new cancellation mechanism. However, the cancellation mechanism and the convex integration scheme used therein still fail when directly applied to the CNS. 

We use Littlewood–Paley theory and intermittent singular convex integration scheme to overcome the geometric difficulty that traditional convex integration techniques cannot exploit the nonlinear term $\partial_x(\rho^{-1}m^2)$ to cancel the Reynolds stress $\partial_xR$ (formally, a positive semi-definite matrix cannot cancel a trace-free matrix near zero). Specifically, we use intermittency to overcome the dissipative effect induced by viscosity and employ a frequency decomposition method so that the nonlinear term makes sense in sub-critical Besov spaces $C\left([0,T];B^{-\theta}_{\infty,1}(\mathbb{T})\right)$.

(ii)\textbf{Sharp $L^2$ threshold for 1-D CNS.} We would prove that for every weak solution $(\varrho,\mathfrak{m})$ defined as in Definition \ref{Def-Weak-Sol-2} to the 1-D CNS \eqref{eq:1d-compressible-NS-constant-viscosity} will additionally satisfy $\mathfrak{u}\in L^2\left(0,T;H^1(\mathbb{T})\right)$. Furthermore, on this basis, we use Lagrangian coordinates to obtain the local well-posedness of weak solutions. The spatial integrability exponent and regularity are sharp for uniqueness in the class of solutions whose nonlinear flux is defined by simultaneous dyadic truncation: uniqueness holds in $C([0,T];L^2(\mathbb T))$, whereas non-uniqueness occurs in $C([0,T];L^{2-\zeta}(\mathbb T))$ for every $0<\zeta<1$, under the same density bounds and regularity assumptions. 

(iii)\textbf{Comparison with the classical well-posedness theory in negative Besov space.}
As is known, Danchin \cite{Danchin_SIAMJMathAnal_2026} proved the local well-posedness for initial data in the critical Besov space 
\[
\rho_0-\bar\rho\in \dot B_{p,1}^{1/p},
\qquad
u_0\in \dot B_{p,1}^{-1+1/p},
\] 
and global well-posedness under the assumption of the sufficiently small initial data.
In constract, we construct infinitely many solutions under the assumption of the same initial data 
\[
\rho\in C_tC_x^\alpha,
\qquad
m\in C_tB_{\infty,1}^{-\theta},
\qquad 0<\theta<\alpha<1.
\]
Thus, our results show that despite the density with H\"older regularity, the uniqueness for large solutions in critical and sub-critical space may fail. 

\medskip
\paragraph{\bf Main difficulties.}
Here, we show the main difficulties caused by the structure of the viscous compressible models and the method that we use to deal with these difficulties.

(i) \textbf{The pressure and density in the compressible fluid.}
Compared to the incompressible models, the density is an unknown 
variable which satisfies the continuity equation. 
In the incompressible case, we often used the pressure to absorb large error terms if they can be written in the gradient form. 
However, it is impossible for the compressible case since the pressure depends on the density. 
It means that the pressure will also change the momentum and lead to more 
complicated calculations. 
Consequently, we must design the oscillation of the momentum and the variation of the density, which must preserve that  
\[
\partial_t z_{q+1}+\partial_x w_{q+1}=0,
\]
where $z_{q+1}$ and $w_{q+1}$ are perturbations for $\rho$ and $m$ respectively. In order to control the $z_{q+1}$, we introduce the time oscillation parameter $\mu$, which is different from the constructions before. 

(ii)\textbf{Reynold stress.}
Another major difficulty in the one-dimensional compressible Navier–Stokes equations arises from the treatment of the Reynolds stress in the convex integration scheme. 
For the incompressible models, we always cancel the $R_q$ by 
\begin{align*}
    \int_{\mathbb{T}^d}
    w_{q+1}\otimes w_{q+1}\,dx
    \approx c \operatorname{Id}-R_q.
\end{align*}
The  term $\div c\Id = \nabla \rho$ can be absorbed into the pressure.
However, it may fail in the compressible models, which is a common difficulty for the compressible equations. 
To overcome this obstruction, we use the homogeneous sobolev space $\Hs$ which can cancel the error in sense of this norm. 

At the same time, it remain the difficulty that how we can define the nonlinear terms. 
We design the $w_{q+1}$ whose support in a frequency annul so that we can define $m^2$ using the paraproduct. 
Also, for hyper-viscous CNS
    $$
    \begin{cases}
    \partial_t \rho + \partial_x (\rho u) = 0, \\
    \partial_t (\rho u) + \partial_x (\rho u^2)
    + \partial_x p(\rho)
    = \partial^k_{x} u,
\end{cases}
    $$
    where $k>2$. 
We can choose $s>1$ sufficiently large to obtain similar non-uniqueness results. More precisely, we can prove the non-uniqueness of weak solutions to the hyper-viscous CNS as well.

(iii)\textbf{A regularity obstacle for the uniqueness in $L^2_x$ space.}
Since the initial momentum $\mathfrak{m}_0$ only belongs to $L^2(\mathbb{T})$, we cannot directly perform standard energy estimates on \eqref{eq:1d-compressible-NS-constant-viscosity}. Therefore, we first consider a linearized system \eqref{eq:linear} and construct an approximate solution $\mathcal{V}$ that possesses energy estimates by employing Galerkin approximation. Then  by using the energy estimates, we transfer the properties of the approximate solution $\mathcal{V}$ to $\mathfrak{m}$, thereby obtaining the velocity dissipation $\mathfrak{u}\in L^2\left(0,T;H^1(\mathbb{T})\right)$. However, since the regularity remains not enough, a direct analysis in Eulerian coordinates leads to a loss of derivatives. Inspired by Danchin \cite{Danchin_SIAMJMathAnal_2026}, we establish energy estimates in Lagrangian coordinates and prove the uniqueness of weak solutions.

    In fact, the local well-posedness Theorem \ref{thm-unique-CNS} can be further extended to the case where vacuum may appear in the density. More precisely, for any initial datum $(\varrho_0,\mathfrak{m}_0)$ satisfy that
    \begin{align*}
        0\leq\varrho_0\in C(\mathbb{T}),\quad\sqrt{\varrho_0}\mathfrak{u}_0\in L^2(\mathbb{T}),\quad\mathfrak{m}_0:=\varrho_0\mathfrak{u}_0.
    \end{align*}
There exits uniqueness weak $(\varrho,\mathfrak{m})$ solution which defines as in Definition \ref{Def-Weak-Sol-2} to the 1-D CNS \eqref{eq:1d-compressible-NS-constant-viscosity}, and satisfy the following regularity for some constant $T>0$:
\begin{align*}
& 0\leq\varrho(t,x)\in C([0,T]\times\mathbb{T}),\quad\sqrt{\varrho}\mathfrak{u}\in C\left([0,T];L^2(\mathbb{T})\right),\\
& \mathfrak{u}\in L^2\left(0,T;L^2(\mathbb{T})\right)\cap L^2\left(0,T;H^1(\mathbb{T})\right),\quad \partial_x\mathfrak{u}\in L^1\left(0,T;L^{\infty}(\mathbb{T})\right).
\end{align*}
\medskip
\paragraph{\bf Organization}
The paper is organized as follows. Firstly, in Section \ref{Sec-Main-Iter}, we present the main iteration estimates, which play a crucial role in the subsequent proof of Theorem \ref{Thm-Nonuniq-CNS}. In Section \ref{Sec-Perturb}, we construct the key building blocks and apply them to the construction of the momentum and density perturbations. Corresponding estimates and certain cancellation identities are provided. In Section \ref{Sec-Rey-Endpt1}, we focus on the treatment of the Reynolds stress, and prove the relevant inductive estimates. Finally, in Section \ref{Sec-Proof-Main} and \ref{sec-uniqueness}, we prove the non-uniqueness Theorem \ref{Thm-Nonuniq-CNS} and local uniqueness Theorem \ref{thm-unique-CNS} respectively.
\medskip

\paragraph{\bf Notations} 
For convenience, we explain some notations used below. 
\begin{enumerate}[\label=\normalfont(\roman*)]
	\item  $X\lesssim Y$ means that $X\leq C Y$ for some constant $C>0$.
	% \item  ${P}_{> 0}f := f- \fint_{\mathbb{T}}f dx $ denotes projection onto nonzero Fourier modes. 
	\item  For $N\geq0$,
    $$
    \|f\|_{C^N_{t,x}}:=
    \sum_{m_1+m_2\leq N} \|\partial_t^{m_1}\partial_x^{m_2} f\|_{L^\infty_{t,x}}.
    $$
    And for $s>0$,
     $$
    \|f\|_{C_t\Hs}
    :=
    \sup_{t\in[0,T]}
    \left(\sum_{\xi\in\mathbb Z\setminus0}\xi^{-2s}|\widehat f(t,\xi)|^2
    \right)^{1/2}.
    $$
\end{enumerate}

\section{Flexibility part: Main iteration} \label{Sec-Main-Iter}

This section describes the main iteration, 
which is important for the proof of main results.
\medskip

\paragraph{\bf Main iteration}
Let us consider the approximate solutions to the following
compressible Navier-Stokes-Reynolds system
\begin{equation}\label{equa-nsr}
    \left\{
    \aligned
    &\p_t \rho_q+\p_x m_q=0,\\
    &\p_t m_q
    -\p_{xx}(\rho_q^{-1}m_q)
    +\p_x\bigl(\rho_q^{-1}m_q^2\bigr)
    +\p_x P(\rho_q)
    =\p_x \rrq .
    \endaligned
    \right.
\end{equation}
where $q\geq 0$, $R_q$ is the Reynolds stress which is a scaler.

Two important quantities measuring the size of relaxed solutions
$(\rq, \m, \rrq)$, $q\in \mathbb{N}$,
are the frequency parameter $\lbb_q$ and the amplitude parameter $\delta_{q}$,
chosen in the following way:
\begin{equation}\label{la}
	\la=a^{(b^q)}, \ \
	\delta_{q}=\lambda_{1}^{3\beta}\lambda_{q}^{-2\beta},
\end{equation}
where $a\in \mathbb{N}$ is a sufficiently large integer,
$\beta>0$ is the regularity parameter,
$b\in 2\mathbb{N}$ is a large integer of multiple $2$ such that
\begin{align} \label{b-beta-ve}
	b>\max\left\{\frac{1000(K+1)}{\varepsilon},\frac{96(K+1)(2-\zeta)}{5\varepsilon\zeta}\right\}, \quad
	0<\beta<\frac{1}{100b^2},\quad s:=1+4\varepsilon,
\end{align}
with $\varepsilon\in \mathbb{Q}_+$ sufficiently small and $K\in\mathbb{Q}_+$ such that
\begin{equation}\label{s-2.4}
	\varepsilon\leq\frac{1}{100}\min\{\alpha,\theta\},\quad K:=\varepsilon\left(\left\lceil\frac{5\max\{\alpha,\theta\}}{\varepsilon}\right\rceil+10\right) \quad \text{and}\quad b\ve\in\mathbb{N}.
\end{equation}

\begin{remark}
    This set of parameters was chosen for the convenience of subsequent estimates. In fact, the following relations will be frequently used in the later estimates concerning the perturbation and the Reynolds stress:
    \begin{align}
        5\max\{\alpha,\theta\}+5\varepsilon+\frac{48(K+1)}{b}<K<5s-5\varepsilon-\frac{48(K+1)}{b},
    \end{align}
    where we use the fact that 
$$
0<s-1=4\varepsilon<\min\{\alpha,\theta\},\quad\frac{48(K+1)}{b}<\min\left\{\frac{\varepsilon}{20},\frac{5\varepsilon\zeta}{2(2-\zeta)}\right\}.
$$
\end{remark}
To make sure a proper time support, we denote 
\begin{align}
    T_q
    :=
    \inf_{t\in[0,T]}
    \left\{
    t
    \,\middle|\,
    \nabla \rho_q(t,\cdot)\neq 0,\;
    m_q(t,\cdot)\neq 0,\;
    R_q(t,\cdot)\neq 0
    \right\},
    \label{eq:Tq}
\end{align}
and 
\begin{align}
    T_{q+1}
    :=
    T_q - \ell_q,
    \label{eq:Tq+1}
\end{align}
for all $q\in\mathbb{N}$ and $\ell_q$ as defined in \eqref{s-3.1}. 
% If $T_0>0$, 
% then we have  
% \begin{align} \label{suppru}
% &T_{q+1}\geq T_q-\delta_{q+2}^{\frac 12}>0.
% \end{align}

\begin{lemma}[Iteration lemma]
\label{lem:iteration-ns}
Let $\alpha$ and $\theta$ be as in Theorem \ref{Thm-Nonuniq-CNS} and $s$ be given as in \eqref{b-beta-ve}.
Assume that
$(\rho_q,m_q,R_q)$
is a smooth solution to \eqref{equa-nsr}
satisfying
\begin{align}
    &  C_1+\la^{-\beta}\leq \rq\leq  C_2-\la^{-\beta}, \label{eq:rho-positive-q}
    \\
    &\|\rho_q\|_{C_{t,x}^N}
    +
    \|m_q\|_{C_{t,x}^N}
    +
    \|\rho_q^{-1}\|_{C_{t,x}^N}
    \lesssim
    \lambda_q^{6(K+1)(N+1)},\quad 1\leq N\leq6,
    \label{eq:rho-m-CN-q}
    \\
    &\|R_q\|_{C_t\Hs}
    \lesssim
    \delta_{q+1},
    \label{eq:Rq-small}
    \\
    &\|R_q\|_{C_{t,x}^N}
    \lesssim
    \lambda_q^{12(K+1)(N+1)},\quad 1\leq N\leq6.
    \label{eq:Rq-CN}
\end{align}
Moreover, we assume  
\begin{align}
    &\rho_q=\bar{\rho},
    \qquad
    m_q=R_q=0
    \qquad
    \text{on }
    [0,T_q]\times\mathbb T,
    \label{eq:time-support-ns-q}
    \\
    &\supp_{\xi}\widehat{m}_q
      \cup
    \supp_\xi
    \widehat{(\rho_{q}-\bar{\rho})}
    \subset
    B(0,\lambda_q^5).
    \label{eq:frequency-ns-q}
\end{align}
Then there exists smooth solution
$(\rho_{q+1},m_{q+1},R_{q+1})$
to \eqref{equa-nsr} satisfying
\begin{align}
    & C_1+\lambda_{q+1}^{-\beta}\leq \rq\leq  C_2-\lambda_{q+1}^{-\beta},
    \label{eq1:rho-positive-q}
    \\
    &\|\rho_{q+1}\|_{C_{t,x}^N}
    +
    \|m_{q+1}\|_{C_{t,x}^N}
    +
    \|\rho_{q+1}^{-1}\|_{C_{t,x}^N}
    \lesssim
    \lambda_{q+1}^{6(K+1)(N+1)},\quad 1\leq N\leq6,
    \label{eq1:rho-m-CN-q}
    \\
    &\|R_{q+1}\|_{C_t\Hs}
    \lesssim
    \delta_{q+2},
    \label{eq1:Rq-small}
    \\
    &\|R_{q+1}\|_{C_{t,x}^N}
    \lesssim
    \lambda_{q+1}^{12(K+1)(N+1)},\quad 1\leq N\leq6,
    \label{eq1:Rq-CN}
\end{align}
and
\begin{align}
    &\rho_{q+1}=\bar{\rho},
    \qquad
    m_{q+1}=R_{q+1}=0
    \qquad
    \text{on }
    [0,T_{q+1}]\times\mathbb T,
    \label{eq1:time-support-ns-q}
    \\
    &\supp_\xi\widehat{m}_{q+1}
    \cup
    \supp_\xi
    \widehat{(\rho_{q+1}-\bar{\rho})}
    \subset
    B(0,\lambda_{q+1}^5).
    \label{eq1:frequency-ns-q}
\end{align}

More precisely, we can define the momentum perturbation 
\begin{align}
    w_{q+1}
    &:=
    m_{q+1}-m_q,
    \label{eq:def-w-ns}
\end{align}
and density perturbation 
\begin{align}
    z_{q+1}(t,x)
    &:=
    \rho_{q+1}(t,x)
    -
    \rho_q(t,x)
    :=
    -\int_0^t
    \partial_x w_{q+1}(s,x)\,ds,
    \label{eq:def-z-ns}
\end{align}

and the perturbations
$w_{q+1}$ and $z_{q+1}$
satisfy the following properties:
\begin{enumerate}[\label=\normalfont(\roman*)]

    \item
    \textit{Frequency localization.}
    \begin{align}
         \supp_\xi\widehat{w}_{q+1}\cup \supp_\xi\widehat{z}_{q+1}
        \subset
        \left\{
        \xi\in\mathbb Z:
        \frac12\lambda_{q+1}^5
        <|\xi|<
        \frac9{10}\lambda_{q+1}^5
        \right\}.
        \label{item:ns-hatw-supp}
    \end{align}

    \item
    \textit{Smallness perturbation
    in low regularity Besov spaces.}
    \begin{align}
        \|w_{q+1}\|_{C_tB_{\infty,1}^{-\theta}}
        +
        \|z_{q+1}\|_{C_tC_{x}^{\alpha}}
        &\lesssim
        \delta_{q+2}.
        \label{item:ns-w-besov}
    \end{align}

    \item \textit{
Smallness of nonlinearity in $C_t\dot{H}_x^{-s}$}
\begin{align}
\label{item:prop-w-nonlinearity}
&\left\|
\rho_q^{-1}w_{q+1}^2
\right\|_{C_t\Hs}
+
\sum_{M\leq 2\lambda_q^5}
\Big(
\left\|
\rho_q^{-1}P_Mm_q\,w_{q+1}
\right\|_{C_t\Hs}
+
\left\|
\rho_q^{-1}w_{q+1}\,P_Mm_q
\right\|_{C_t\Hs}
\Big)
\lesssim
\delta_{q+1},
\end{align}
where $M$ ranges over dyadic integers.
\end{enumerate}
\end{lemma}
% \begin{remark}
%     For hyper-viscous CNS
%     $$
%     \begin{cases}
%     \partial_t \rho + \partial_x (\rho u) = 0, \\
%     \partial_t (\rho u) + \partial_x (\rho u^2)
%     + \partial_x p(\rho)
%     = \partial^k_{x} u,
% \end{cases}
%     $$
%     where $k>2$. We can choose $s>1$ sufficiently large to obtain a similar iteration lemma, that is, we can prove the non-uniqueness of weak solutions to the hyper-viscous CNS as well.
% \end{remark}

\section{Flexibility part: Constructions of momentum and density perturbations}  \label{Sec-Perturb}

In this section, we aim to construct momentum and density perturbations. To this end, we need the following parameters:
\begin{align}\label{s-3.1}   r:=\lambda_{q+1}^{-10\varepsilon},\quad\tau:=\lambda_{q+1}^2,\quad\widetilde{\sigma}:=\lambda^5_{q+1},\quad\sigma:=\frac{3}{4}\widetilde{\sigma},\quad\mu:=\lambda_{q+1}^K,\quad\ell:=\lambda_q^{-48(K+1)},
\end{align}
where $\varepsilon$ and $K$ satisfy \eqref{s-2.4}.

\subsection{Intermittency spatial building blocks.}

Let $\phi : \mathbb{R} \to \mathbb{R}$ be a smooth cut-off function supported on
the interval $[-1,1]$
and normalize $\phi$ to satisfy
\begin{equation}\label{e4.91}
	\int_{\mathbb{R}} \phi^2(x)\d x = 1,
\end{equation}
and 
\begin{equation}\label{e4.92}
  \int_{\mathbb{R}} \phi(x) \d x = 0.
\end{equation}
The corresponding rescaled cut-off functions are defined by
\begin{equation*}
	\phi_{\rs}(x) := {\rs^{-\frac{1}{2}}}\phi\left(\frac{x}{\rs}\right), 
\end{equation*}
Here,  $\phi_{\rs}$ is supported on the interval $[-r,r]$ where $r$ satisfies \eqref{s-3.1}.
By an abuse of notation,
we periodize $\phi_{\rs}$ so that
they are treated as periodic functions defined on $\mathbb{T}$.

To simplify notations, we set
\begin{align}\label{snp-endpt2}
	\phi_{(r)}(x) := \phi_{r}(\lambda r x).
\end{align}
Then,
$\phi_{(r)}(x)$ is  mean zero on $\T$ with 
\begin{align} 
     \fint_{\mathbb{T}} \phi_{(r)}^2(x) \d x =1.
\end{align} 
\begin{lemma} [\cite{Beekie_Buckmaster_Vicol_AnnPDE_2020}\textit{Lemmas 5.1-5.2}] 
    \label{buildingblockestlemma}
	For any $p \in [1,\infty]$ and $N \in \mathbb{N}$, we have
	\begin{align}
		&\left\|\nabla^{N} \phi_{(r)}\right\|_{L^{p}}%+\left\|\nabla^{N} \phi_{(r)}\right\|_{L^{p}_{x}}
		\lesssim {r}^{\frac 1p- \frac12}  \lambda^{N}.  \label{intermittent estimates2-endpt2}
	\end{align}
\end{lemma}

\subsection{Momentum perturbation}  \label{Subsec-Velo-perturb}

We are now in the stage to construct the momentum perturbation,
which mainly consists of the amplitudes,
the principal perturbation, the frequency localization corrector and the temporal corrector.
A set of algebraic identities and analytic estimates
will also be given,
which are important to run the convex integration iterative scheme.

To begin with, let us first construct the amplitudes,
which play an important role in the cancellation
between the zero frequency part of the nonlinearity and the old Reynolds stress.
\medskip

\paragraph{\bf Amplitudes}
In order to ensure that the temporal support of perturbation
is compatible with that of the Reynolds stress $R_q$,
we choose the smooth temporal cut-off function $f: [0,T]\rightarrow [0,1]$
such that
\begin{itemize}
	\item $0\leq f\leq 1$ and $f \equiv 1$ on $\supp_t R_q$;
	\item $\supp_t f\subseteq N_{\ell}(\supp_t R_q )$;
	\item $\|f \|_{C_t^N}\lesssim \ell^{-N}$,\ \  $N>0$.
\end{itemize}

We now define the amplitudes of the momentum perturbations by
\begin{equation}\label{akb}
	A_q(t,x):=  \sqrt{2} f (t) \rho_q^{\frac12}(t,x)(2\|R_q\|_{L_{t,x}^{\infty}} - R_q)^{\frac12}.
\end{equation}

\begin{lemma} [Estimates of amplitudes] \label{mae-endpt1}
Let $\ell$ be as in \eqref{s-3.1}. we have 
	\begin{align}
		\label{mag amp estimates}
		& \norm{ A_q }_{C_{t,x}} \lesssim \ell^{-1},\ \ \norm{ A_q }_{C_{t,x}^N} \lesssim \ell^{-2N},\quad 1\leq N\leq6.
    \end{align}
\end{lemma}
\begin{proof}
    By \eqref{eq:rho-m-CN-q}, \eqref{eq:Rq-CN} and \eqref{akb}, we obtain
    \begin{align*}
        \norm{A_q}_{C_{t,x}}
        \lesssim
        \norm{f}_{C_t}
        \norm{\rho_q}_{C_{t,x}}^{\frac12}
        \norm{
        \left(2\norm{R_q}_{L_{t,x}^{\infty}}-R_q\right)^{\frac12}
        }_{C_{t,x}} 
        \lesssim \ell^{-1}.
    \end{align*}

    Next, by the Leibniz rule, we have
    \begin{align}
        \norm{A_q}_{C_{t,x}^{N}}
        &\lesssim
        \sum_{\substack{
            N_1+N_2+N_3=N\\
            N_1,N_2,N_3\geq 0
        }}
        \norm{f}_{C_t^{N_1}}
        \norm{\rho_q^{\frac12}}_{C_{t,x}^{N_2}}
        \norm{
        \left(2\norm{R_q}_{L_{t,x}^{\infty}}
        -R_q\right)^{\frac12}
        }_{C_{t,x}^{N_3}}
        \notag\\
        &\lesssim
        \sum_{N_1+N_2+N_3=N}
        \ell^{-N_1}
        \ell^{-N_2}
        \ell^{-N_3-1}
        \notag\\
        &\lesssim \ell^{-2N}.
    \end{align}
    This completes the proof.
\end{proof}

\medskip

The principal part of the momentum perturbation which is defined as follows:
\begin{align}  \label{pv}
		w_{q+1}^{(p)} &:= A_q\phi_{(r)}\cos(2\pi \sigma (x+\mu t)),
\end{align} 
where $\sigma$ and $\mu$ are given as in \eqref{s-3.1}. We also need the frequency corrector is defined by
\begin{align}
    w_{q+1}^{(c)}
    =
    &-P_{\geq\tau}(A_q)
    P_{\leq\tau}(\phi_{(r)})
    \cos\left(
    2\pi\sigma(x+\mu t)
    \right)
    \notag\\
    &
    -A_q
    P_{\geq\tau}(\phi_{(r)})
    \cos\left(
    2\pi\sigma(x+\mu t)
    \right).
\end{align}
Then, by a direct calculation, 
we get  the identity
\begin{equation}\label{principal-frequency}
    w_{q+1}^{(p)}
    +
    w_{q+1}^{(c)}
    =
    P_{\leq \tau}
    \left(
    A_q
    \right)
     P_{\leq \tau}
    \left(
    \phi_{(r)}
    \right)
    \cos\left(
    2\pi\sigma(x+\mu t)
    \right).
\end{equation}

\paragraph{\bf Momentum perturbation}
Now, we define the momentum perturbation at level $q+1$  by
	\begin{align}
		w_{q+1} &:= w_{q+1}^{(p)} + w_{q+1}^{(c)}.
		\label{velocity perturbation}
	\end{align}
Note that, by the constructions above,
$w_{q+1}$ is mean-free but not divergence-free. 
The new momentum field $m_{q+1}$ at level $q+1$ is defined by
	\begin{align}
		& m_{q+1}:= m_q + w_{q+1}.
		\label{q+1 velocity}
	\end{align}
We note that 
\begin{lemma}[\cite{Cheskidov_Hou_arXiv_2026}\textit{Lemma 6.2}]
    \label{lemma:arithmetic-sigma}
    For large enough $a$, parameters $\lambda_{q+1}$ as in \eqref{la}, and $\tau $, $\sigma$ and $\tilde{\sigma}$ given as in \eqref{s-3.1}, we can get 
    \[(\sigma - 2\tau,\sigma + 2\tau) \cup (-\sigma- 2\tau , -\sigma + 2\tau)  \subset \left\{k \in \mathbb{Z}:\frac{1}{2} \tilde{\sigma} < |\xi| < \frac{9}{10} \tilde{\sigma} \right\}. \]
\end{lemma}
\noindent Now, we use it to analyze the frequency support of $w_{q+1}$.
\begin{lemma}
    \label{lemma:supp}
    Given $\tau,\sigma \ge1$ as in \eqref{s-3.1}, the perturbations
    $w_{q+1}$ defined in \eqref{velocity perturbation} 
    satisfies 
    \begin{align}
        \label{e:supp-hatw}
        &\operatorname{supp}_{\xi}\widehat{z}_{q+1}
        \cup \supp_{\xi} \widehat{w}_{q+1} \subset \left\{  \xi \in \mathbb{Z}:\frac{1}{2} \tilde{\sigma} < |\xi| < \frac{9}{10} \tilde{\sigma} \right\},\\
        \label{e:supp-hatu}
        &\supp_{\xi} {\hat{u}}_{q+1} \subset B(0,\lambda_{q+1}^5).
    \end{align}
    and
    \begin{align}
        w_{q+1}=z_{q+1}=0 \qquad \text{on } [0,T_{q+1}]\times\mathbb{T}.
    \end{align}
\end{lemma}
\begin{proof}
By the definition of the Littlewood--Paley projection, we have 
\[
\operatorname{supp}_{\xi}
\widehat{P_{\leq\tau}(A_q)}
\subset B(0,\tau),
\qquad
\operatorname{supp}_{\xi}
\widehat{P_{\leq\tau}(\phi_{(r)})}
\subset B(0,\tau).
\]
Since 
\[
\operatorname{supp}_{\xi}
\mathcal{F}_x
\left[
\cos\left(2\pi\sigma(x+\mu t)\right)
\right]
\subset
\{\sigma,-\sigma\},
\]
we can get 
\begin{align*}
\operatorname{supp}_{\xi}\widehat{w}_{q+1}
\subset
B(\sigma,2\tau)
\cup
B(-\sigma,2\tau).
\end{align*}
By Lemma~\ref{lemma:arithmetic-sigma},
\[
B(\sigma,2\tau)
\cup
B(-\sigma,2\tau)
\subset
\left\{
\xi\in\mathbb Z:
\frac12\tilde{\sigma}<|\xi|<\frac9{10}\tilde{\sigma}
\right\}.
\]
Therefore,
\[
\operatorname{supp}_{\xi}\widehat{w}_{q+1}
\subset
\left\{
\xi\in\mathbb Z:
\frac12\tilde{\sigma}<|\xi|<\frac9{10}\tilde{\sigma}
\right\},
\]
which proves \eqref{e:supp-hatw}. 
Since $\supp_{\xi} {\hat{u}}_{q} \subset B(0,\lambda_{q}^5)$ and $u_{q+1} = u_q + w_{q+1} $, 
we can get \eqref{e:supp-hatu} directly.

For the support of time, we have 
\begin{align*}
\operatorname{supp}_t w_{q+1}
\subset [T_q-\ell_q/2,T].
\end{align*} 
Hence, 
\begin{align*}
w_{q+1}=0
\qquad \text{on } [0,T_{q+1}]\times\mathbb{T}.
\end{align*}
By the definitions of
$z_{q+1}$, we have 
\begin{align*}
\operatorname{supp}_{\xi}\widehat{z}_{q+1}
\cup
\operatorname{supp}_{\xi}\widehat{w}_{q+1}
\subset 
\left\{
\xi\in\mathbb Z:
\frac12\tilde{\sigma}<|\xi|<\frac9{10}\tilde{\sigma}
\right\}.
\end{align*}
and 
\begin{align*}
z_{q+1}(t,x)
=-\int_0^t\partial_x w_{q+1}(s,x)\,\mathrm{d}s
=0,
\end{align*}
for any $(t,x)\in[0,T_{q+1}]\times\mathbb{T}$.
\end{proof}

\paragraph{\bf Density perturbation}
Because the momentum perturbation $w_{q+1}$ is not divergence-free,
we should further construct the density perturbation
such that the transport equation in \eqref{equa-nsr} is valid at level $q+1$.

For this purpose, we define the density perturbation by
\begin{align}
\label{def_z}
z_{q+1}(t,x)
&:=
-\int_0^t \partial_x w_{q+1}(s,x)\,ds
\notag\\
&=
-\frac{1}{\mu}
P_{\leq\tau}(A_q)(t,x)
P_{\leq\tau}(\phi_{(r)})(x)
\cos\bigl(2\pi\sigma(x+\mu t)\bigr)
\notag\\
&\quad
+\frac{1}{2\pi\sigma\mu}
\Bigg[
\frac{1}{\mu}
P_{\leq\tau}(\partial_t A_q)(t,x)
P_{\leq\tau}(\phi_{(r)})(x)
\notag\\
&\qquad\qquad
-
P_{\leq\tau}(\partial_x A_q)(t,x)
P_{\leq\tau}(\phi_{(r)})(x)
\notag\\
&\qquad\qquad
-
P_{\leq\tau}(A_q)(t,x)
P_{\leq\tau}(\partial_x\phi_{(r)})(x)
\Bigg]
\sin\bigl(2\pi\sigma(x+\mu t)\bigr)
\notag\\
&\quad
-\frac{1}{2\pi\sigma\mu}
\int_0^t
\Bigg[
\frac{1}{\mu}
P_{\leq\tau}(\partial_{ss}A_q)(s,x)
P_{\leq\tau}(\phi_{(r)})(x)
\notag\\
&\qquad\qquad
-
P_{\leq\tau}(\partial_{sx}A_q)(s,x)
P_{\leq\tau}(\phi_{(r)})(x)
\notag\\
&\qquad\qquad
-
P_{\leq\tau}(\partial_s A_q)(s,x)
P_{\leq\tau}(\partial_x\phi_{(r)})(x)
\Bigg]
\sin\bigl(2\pi\sigma(x+\mu s)\bigr)\,ds .
\end{align}
Then, the new density at level $q+1$ is defined by
\begin{align}\label{def-rqq}
\rqq:=\rho_{q}+z_{q+1}.
\end{align}
Thus, we have
\begin{align}
\p_t \rqq+\partial_x \mq= \p_t z_{q+1}+\partial_x w_{q+1}=0,
\end{align}
which satisfies the transport equation in \eqref{equa-nsr} at level $q+1$. 

\medskip

\paragraph{\bf Estimates of momentum and density perturbations}
Here, we give the key estimates of the momentum and density perturbations below. 

\begin{proposition}
[Estimates of momentum and density perturbations]
\label{prop:momentum-density-estimates}
For any $p\in[1,\infty]$, $\theta>0$, $0<\alpha<1$,
and integers $1 \leq N \leq 6$, the following estimates hold:
\begin{align}
    \|w_{q+1}^{(p)}\|_{C_tL_x^{p}}
    &\lesssim
    \ell^{-1}r^{\frac1p-\frac12},
    \label{eq:wp-Lp}
    \\
    \|w_{q+1}^{(c)}\|_{C_tL_x^{p}}
    &\lesssim
     \tau^{-1}\ell^{-2}
    r^{\frac1p-\frac12}
    +
    \tau^{-1}\ell^{-1}
    \lambda r^{\frac1p-\frac12},
    \label{eq:wc-Lp}
    \\
    \|w_{q+1}\|_{C_tB_{\infty,1}^{-\theta}}
    &\lesssim
    \ell^{-1}\sigma^{-\theta}
    r^{-\frac12},
    \label{eq:w-Besov}
    \\
    \|w_{q+1}\|_{C_{t,x}^N}
    &\lesssim
    \ell^{-1}(\sigma\mu)^N
    r^{-\frac12}.
    \label{eq:w-CN}
\end{align}
Moreover,
\begin{align}
    \|z_{q+1}\|_{C_tC_x}
    &\lesssim
    \ell^{-1}\mu^{-1}
    r^{-\frac12},
    \label{eq:z-C0}
    \\
    \|z_{q+1}\|_{C_tC_x^{\alpha}}
    &\lesssim
    \ell^{-1}\mu^{-1}
    \sigma^\alpha
    r^{-\frac12},
    \label{eq:z-Calpha}
    \\
    \|z_{q+1}\|_{C_{t,x}^{N}}
    &\lesssim
    \ell^{-1}\mu^{-1}
    (\sigma\mu)^N
    r^{-\frac12},
    \label{eq:z-CN}
    \\
    \|\rho_{q+1}^{-1}-\rho_q^{-1}\|_{C_tC_x}
    &\lesssim
    \ell^{-1}\mu^{-1}
    r^{-\frac12}.
    \label{eq:rho-inverse-C0}
\end{align}
\end{proposition}
\begin{proof}
By \eqref{principal-frequency} and Hölder's
inequality, we can get 
\begin{align}
    &\|w_{q+1}^{(p)}\|_{C_tL_x^p}
    \notag\\
    &=
    \left\|
    A_q\phi_{(r)}
    \cos\bigl(2\pi\sigma(x+\mu t)\bigr)
    \right\|_{C_tL_x^p}
    \notag\\
    &\lesssim
    \|A_q\|_{C_{t,x}}
    \|\phi_{(r)}\|_{L_x^p}
    \notag\\
    &\lesssim
    \ell^{-1}r^{\frac1p-\frac12}.
\end{align}
This proves \eqref{eq:wp-Lp}. 

For \eqref{eq:wc-Lp}, we have 
\begin{align}
    &\|w_{q+1}^{(c)}\|_{C_tL_x^p}
    \lesssim
    \|P_{\geq\tau}(A_q)\|_{C_{t,x}}
    \|P_{\leq\tau}(\phi_{(r)})\|_{L_x^p}
    +
    \|A_q\|_{C_{t,x}}
    \|P_{\geq\tau}(\phi_{(r)})\|_{L_x^p}
    \notag\\
    &\lesssim
    \tau^{-1}
    \|A_q\|_{C_{t,x}^1}
    \|\phi_{(r)}\|_{L_x^p}
   +
    \tau^{-1}
    \|A_q\|_{C_{t,x}}
    \|\partial_x\phi_{(r)}\|_{L_x^p}
    \notag\\
    &\lesssim
    \tau^{-1}\ell^{-2}
    r^{\frac1p-\frac12}
    +
    \tau^{-1}\ell^{-1}
    \lambda r^{\frac1p-\frac12}.
\end{align}

By using Lemma \ref{lemma:supp}, \eqref{eq:wp-Lp} and \eqref{eq:wc-Lp}, we can get  
\begin{align}
    \|w_{q+1}\|_{C_tB_{\infty,1}^{-\theta}}
    \lesssim
    \ell^{-1}\sigma^{-\theta}
    r^{-\frac12},
\end{align}
which proves \eqref{eq:w-Besov}.

Now we estimate  $\|w_{q+1}\|_{C_{t,x}^N}$. 
By Leibniz's rule, we have
\begin{align}
&\partial_t^j\partial_x^n w_{q+1}
\notag\\
&=
\sum_{\substack{
j_1+j_2=j\\
n_1+n_2+n_3=n
}}
C_{j_1,j_2,n_1,n_2,n_3}\,
\partial_t^{j_1}\partial_x^{n_1}
P_{\leq\tau}(A_q)
\,
\partial_x^{n_2}
P_{\leq\tau}(\phi_{(r)})
\partial_t^{j_2}\partial_x^{n_3}
\cos\bigl(2\pi\sigma(x+\mu t)\bigr).
\label{eq:w-CN-Leibniz}
\end{align}
where nonnegative integers $j,n$ satisfies
$j+n\leq N$.
So we can get 
\begin{align}
\left\|w_{q+1}\right\|_{C_{t,x}^N}
&\lesssim
\sum_{j+n\leq N}\sum_{\substack{
j_1+j_2=j\\
n_1+n_2+n_3=n
}}
\left\|
\partial_t^{j_1}\partial_x^{n_1}A_q
\right\|_{C_{t,x}}
\left\|
\partial_x^{n_2}\phi_{(r)}
\right\|_{C_x}
(\sigma\mu)^{j_2+n_3}
\notag\\
&\lesssim
\ell^{-1}
(\sigma\mu)^N
r^{-\frac12}.
\label{eq:wp-CN-derivative}
\end{align}
This proves \eqref{eq:w-CN}. 

Next, we consider the density perturbation. 
By using \eqref{def_z}, 
\begin{align}
\|z_{q+1}\|_{C_tC_x}
&\lesssim
\frac{1}{\mu}
\|P_{\leq\tau}(A_q)\|_{C_{t,x}}
\|P_{\leq\tau}(\phi_{(r)})\|_{C_x}
\notag\\
&\quad
+
\frac{1}{\sigma\mu}
\Bigg[
\frac{1}{\mu}
\|P_{\leq\tau}(\partial_tA_q)\|_{C_{t,x}}
\|P_{\leq\tau}(\phi_{(r)})\|_{C_x}
\notag\\
&\qquad\qquad
+
\|P_{\leq\tau}(\partial_xA_q)\|_{C_{t,x}}
\|P_{\leq\tau}(\phi_{(r)})\|_{C_x}
\notag\\
&\qquad\qquad
+
\|P_{\leq\tau}(A_q)\|_{C_{t,x}}
\|P_{\leq\tau}(\partial_x\phi_{(r)})\|_{C_x}
\Bigg]
\notag\\
&\quad
+
\frac{1}{\sigma\mu}
\int_0^t
\Bigg[
\frac{1}{\mu}
\|P_{\leq\tau}(\partial_{ss}A_q)(s)\|_{C_x}
\|P_{\leq\tau}(\phi_{(r)})\|_{C_x}
\notag\\
&\qquad\qquad
+
\|P_{\leq\tau}(\partial_{sx}A_q)(s)\|_{C_x}
\|P_{\leq\tau}(\phi_{(r)})\|_{C_x}
\notag\\
&\qquad\qquad
+
\|P_{\leq\tau}(\partial_sA_q)(s)\|_{C_x}
\|P_{\leq\tau}(\partial_x\phi_{(r)})\|_{C_x}
\Bigg]\,ds
\notag\\
&\lesssim
\ell^{-1}\mu^{-1}r^{-\frac12}
+
\frac{1}{\sigma\mu}
\left(
\mu^{-1}\ell^{-2}
+
\ell^{-2}
+
\ell^{-1}\tau
\right)
r^{-\frac12}
\notag\\
&\quad
+
\frac{1}{\sigma\mu}
\left(
\mu^{-1}\ell^{-4}
+
\ell^{-4}
+
\ell^{-2}\tau
\right)
r^{-\frac12}
\notag\\
&\lesssim
\ell^{-1}\mu^{-1}r^{-\frac12}.
\label{eq:z-C0-proof}
\end{align}
Moreover, we can calculate as 
\begin{align}
\|z_{q+1}\|_{C_{t,x}^N}
&\lesssim
\sum_{0\leq j+k\leq N}
\|\partial_t^j\partial_x^k z_{q+1}\|_{C_{t,x}}
\notag\\
&\lesssim
\ell^{-1}r^{-\frac12}
\left(
\mu^{-1}\sigma^N
+
\sum_{1\leq j\leq N}
\sigma^{N-j+1}(\sigma\mu)^{j-1}
\right)
\notag\\
&\lesssim
\ell^{-1}r^{-\frac12}
\left(
\mu^{-1}\sigma^N
+
\sum_{1\leq j\leq N}
\sigma^N\mu^{j-1}
\right)
\notag\\
&\lesssim
\ell^{-1}\mu^{-1}(\sigma\mu)^N
r^{-\frac12}.
\end{align}
By interpolation, we can get 
\begin{align}
    \|z_{q+1}\|_{C_tC_x^\alpha}
    \lesssim
    \ell^{-1}\mu^{-1}
    \sigma^\alpha
    r^{-\frac12}. 
    \label{eq:z-Calpha-proof-final}
\end{align}

Finally, we estimate \eqref{eq:rho-inverse-C0}. Since 
\begin{align}
    \rho_{q+1}
    =
    \rho_q+z_{q+1},
\end{align}
we can get 
\begin{align}
    \|\rho_{q+1}^{-1}
    -
    \rho_q^{-1}\|_{C_tC_x}
    &\leq
    \|\rho_q^{-1}\|_{C_tC_x}
    \|\rho_{q+1}^{-1}\|_{C_tC_x}
    \|z_{q+1}\|_{C_tC_x}
    \notag\\
    &\lesssim
    \|z_{q+1}\|_{C_tC_x}
    \notag\\
    &\lesssim
    \ell^{-1}\mu^{-1}
    r^{-\frac12}.
\end{align}
This completes
the proof of the proposition.
\end{proof}
\medskip

\paragraph{\bf Verification of inductive estimates for density and momentum perturbations.}
In the stage, we give the proof of inductive estimates \eqref{eq1:rho-positive-q}--\eqref{eq1:rho-m-CN-q} for density and momentum perturbations.
For \eqref{eq1:rho-positive-q}, by using \eqref{eq:rho-positive-q} and \eqref{eq:z-C0}, we can get 
\begin{align}  \label{rhoq1-bdd.1}
	\rqq \leq \rho_{q}+\|\thq\|_{C_{t,x}} \leq  C_2-\frac12\la^{-\beta}+\ell^{-1}\mu^{-1}
    r^{-\frac12} \leq C_2-\lambda_{q+1}^{-\beta}.
\end{align}
Similarly, we also have
\begin{align}  \label{rhoq1-bdd.2}
	\rqq \geq \rho_{q}-\|\thq\|_{C_{t,x}} \geq C_1+\frac12\la^{-\beta}-\ell^{-1}\mu^{-1}
    r^{-\frac12}\geq C_1+\laq^{-\beta}.
\end{align}
By \eqref{def_z} and Lemma \ref{lemma:supp}, we obtain 
\begin{align}
    \int_{\mathbb T} z_{q+1}(t,x)\,dx
    &=
    -\int_0^t
    \int_{\mathbb T}
    \partial_x w_{q+1}(s,x)\,dx\,ds =0.
\end{align}
Thus, we have 
\begin{align}
\int_{\mathbb{T}}\rho_{q+1}(t,x)\d x= \int_{\mathbb{T}} \rho_\ell(t,x)\d x+ \int_{\mathbb{T}} z_{q+1}(t,x)\d x= \int_{\mathbb{T}} \rho_q(t,x)\d x,
\end{align}
for all $t\in [0,T]$. 
Moreover, by using \eqref{eq:rho-m-CN-q} and \eqref{eq:z-CN}, we have 
\begin{align}
\|\rho_{q+1}\|_{C_{t,x}^N}
&\leq
\|\rho_q\|_{C_{t,x}^N}
+\|z_{q+1}\|_{C_{t,x}^N}
\notag\\
&\lesssim
\lambda_q^{6(K+1)(N+1)}
+\ell^{-1}\mu^{-1}(\sigma\mu)^N r^{-\frac12}
\notag\\
&\lesssim
\lambda_{q+1}^{6(K+1)(N+1)}.
\end{align}
 Similarly, we can get 
\begin{align}
\|\rho_{q+1}^{-1}\|_{C_{t,x}^N}
&\lesssim
\sum_{k=1}^{N}
\sum_{\substack{
j_1+\cdots+j_k=N\\
j_i\geq1}}
\prod_{i=1}^{k}
\|\rho_{q+1}\|_{C_{t,x}^{j_i}}
\notag\\
&\lesssim
\lambda_{q+1}^{6(K+1)(N+1)}.
\end{align}
Finally, we can obtain 
\begin{align}
\|m_{q+1}\|_{C_{t,x}^N}
&\leq
\|m_q\|_{C_{t,x}^N}
+\|w_{q+1}\|_{C_{t,x}^N}
\notag\\
&\lesssim
\lambda_q^{6(K+1)(N+1)}
+\ell^{-1}(\sigma\mu)^N r^{-\frac12}
\notag\\
&\lesssim
\lambda_{q+1}^{6(K+1)(N+1)}.
\label{3.43}
\end{align}
This gives \eqref{eq1:rho-m-CN-q}.

\section{Flexibility part: Reynolds stress}   \label{Sec-Rey-Endpt1}

In this section, we mainly treat the Reynolds stress and verify the inductive estimates.  

\subsection{Decomposition of Reynolds stress}
By replacing $q+1$ with $q$, we derive that 
\begin{align}
\partial_x R_{q+1}
&=
\partial_t
\left(
w_{q+1}^{(p)}
+
w_{q+1}^{(c)}
\right)
\notag\\
&\quad
-
\partial_{xx}
\Big(
\rho_q^{-1} w_{q+1}
+
(\rho_{q+1}^{-1}-\rho_q^{-1})m_q
+
(\rho_{q+1}^{-1}-\rho_q^{-1})w_{q+1}
\Big)
\notag\\
&\quad
+
\underbrace{
\partial_x
\Big(
2\rho_{q+1}^{-1}m_q w_{q+1}
+
(\rho_{q+1}^{-1}-\rho_q^{-1})m_q^2
\Big)
}_{\partial_x R_{\mathrm{lin}}}
\notag\\
&\quad
+
\underbrace{
\partial_x
\Big(
(\rho_{q+1}^{-1}-\rho_q^{-1})w_{q+1}^2
+
\rho_q^{-1}\big(w_{q+1}^{(p)}\big)^2
+
R_q
\Big)
}_{\partial_x R_{\mathrm{osc}}}
\notag\\
&\quad
+
\underbrace{
\partial_x
\Big(
\rho_q^{-1}
w_{q+1}^{(c)}
w_{q+1}
+
\rho_q^{-1}w_{q+1}^{(p)}
w_{q+1}^{(c)}
\Big)
}_{\partial_x R_{\mathrm{cor}}}
\notag\\
&\quad
+
\underbrace{
\partial_x p(\rho_{q+1})
-
\partial_x p(\rho_q)
}_{\partial_x R_{\mathrm{pre}}}.
\label{eq:1d-stress-decomposition}
\end{align}
Applying the inverse-divergence operator as in \eqref{inverse_divergence}, we may choose a new Reynolds stress at level $q+1$
composed of four parts
\begin{align}\label{rucom}
R_{q+1} := R_{lin} +  R_{osc}+R_{cor}+ R_{pre},
\end{align}
where the linear error
\begin{align}   \label{rup}
R_{lin} & :=\mathcal{R}\partial_t
\left(
w_{q+1}^{(p)}
+
w_{q+1}^{(c)}
\right)
\notag\\
&\quad
-
\mathcal{R}\partial_{xx}
\Big(
\rho_q^{-1} w_{q+1}
+
(\rho_{q+1}^{-1}-\rho_q^{-1})m_q
+
(\rho_{q+1}^{-1}-\rho_q^{-1})w_{q+1}
\Big)
\notag\\
&\quad
+
\mathcal{R} \partial_x
\Big(
2\rho_{q+1}^{-1}m_q w_{q+1}
+
(\rho_{q+1}^{-1}-\rho_q^{-1})m_q^2
\Big)\notag\\
&:= R_{lin,1} +  R_{lin,2} +  R_{lin,3}, 
\notag\\
\end{align}
the oscillation error
\begin{align}\label{rou}
	R_{osc}
   :=\mathcal{R}\partial_x
\Big(
(\rho_{q+1}^{-1}-\rho_q^{-1})w_{q+1}^2
+
\rho_q^{-1}\big(w_{q+1}^{(p)}\big)^2
+
R_q
\Big)
\end{align}
 the corrector error
\begin{align}  \label{rup2}
	 {R}_{cor} &
	:= \mathcal{R}\partial_x
\Big(
\rho_q^{-1}
w_{q+1}^{(c)}
w_{q+1}
+
\rho_q^{-1}w_{q+1}^{(p)}
w_{q+1}^{(c)}
\Big),
\end{align}
the pressure error
\begin{align}  \label{rpre}
	R_{pre} &
	:= \mathcal{R} \partial_x ( P(\rho_{q+1}) -  P(\rho_q)).
\end{align} 

For the oscillation error, we can calculate as 
\begin{align}
    &\rho_q^{-1}\bigl(w_{q+1}^{(p)}\bigr)^2+R_q
    \notag\\
    &=
    \rho_q^{-1}A_q^2\phi_{(r)}^2
    \cos^2\bigl(2\pi\sigma(x+\mu t)\bigr)+R_q
    \notag\\
    &=
    2\|R_q\|_{L^\infty_{t,x}}
    +
    \frac{1}{2} \rho_q^{-1} A_q^2 P_{>(\lambda r)}(\phi_{(r)}^2)
    +
    \frac{1}{2} \rho_q^{-1}  A_q^2\phi_{(r)}^2\cos\bigl(4\pi\sigma(x+\mu t)\bigr).
\end{align}

\subsection{Verification of $C_t\Hs$-decay of Reynolds stress}

\begin{lemma}[Estimates of the Reynolds stress]
\label{lem:stress-estimates}
For $s>1$, 
we have the following estimates:
\begin{align}
    \|R_{osc}\|_{C_t\dot H_x^{-s}}
    &\lesssim
    \ell^{-3}(\lambda r)^{-1}r^{-\frac12}
    +\ell^{-2}\sigma^{-s}r^{-\frac12}
    \notag\\
    &\quad+
    \tau^{-1}\ell^{-2}\lambda
    +\mu^{-1}\ell^{-3}r^{-\frac12},
    \label{eq:osc-Hs-estimate}
    \\
    \|R_{lin}\|_{C_t\dot H_x^{-s}}
    &\lesssim
    \mu\sigma^{-s}\ell^{-1}+\sigma^{1-s}\ell^{-1}+ \tau^{-1}\ell^{-2}
    \notag\\
    &\quad+
      +\ell^{-2}\mu^{-1}r^{\frac12}+\ell^{-2}r^{\frac12},
    \label{eq:lin-Hs-estimate}
    \\
    \|R_{cor}\|_{C_t\dot H_x^{-s}}
    &\lesssim
    \tau^{-1}\ell^{-2}\lambda r^{-1},
    \label{eq:cor-Hs-estimate}
    \\
    \|R_{pre}\|_{C_t\dot H_x^{-s}}
    &\lesssim
    \mu^{-1}\ell^{-1}r^{-\frac12}.
    \label{eq:pre-Hs-estimate}
\end{align}
\end{lemma}

\begin{proof}
First, we estimate the oscillation error $R_{osc}$. 
By the definition of $R_{osc}$,  we can write
\begin{align}
    R_{osc}
    &=
    R_{osc,1}
    +
    R_{osc,2}
    +
    R_{osc,3},
\end{align}
where
\begin{align}
    R_{osc,1}
    &:=
    (\rho_{q+1}^{-1}-\rho_q^{-1})
    w_{q+1}^2,
    \\
    R_{osc,2}
    &:=
    \frac{1}{2} \rho_q^{-1} A_q^2 P_{>(\lambda r)}(\phi_{(r)}^2),
    \\
    R_{osc,3}
    &:=
    \frac{1}{2} \rho_q^{-1}  A_q^2\phi_{(r)}^2\cos\bigl(4\pi\sigma(x+\mu t)\bigr).
\end{align}
For $R_{osc,1}$, by
\eqref{eq:rho-inverse-C0},
we obtain
\begin{align}
    &\|R_{osc,1}\|_{C_t\dot H_x^{-s}}
    \notag\\
    &\leq
    \left\|
    (\rho_{q+1}^{-1}-\rho_q^{-1})
    w_{q+1}^2
    \right\|_{C_tL_x^1}
    \notag\\
    &\leq
    \|\rho_{q+1}^{-1}-\rho_q^{-1}\|_{C_{t,x}}
    \|w_{q+1}\|_{C_tL_x^2}^2 \lesssim \mu^{-1}\ell^{-3}r^{-\frac12}.
    \end{align}
Next, we estimate $R_{osc,2}$ as 
\begin{align}
    &\|R_{osc,2}\|_{C_t\dot H_x^{-s}}
    \notag\\
    &\leq
    \left\|
    \rho_q^{-1}A_q^2
    \right\|_{C_tC_x^1}
    \left\|
    P_{>(\lambda r)}(\phi_{(r)}^2)
    \right\|_{L^2}
    \notag\\
    &\leq
    (\lambda r)^{-1}
    \left\|
    \rho_q^{-1}A_q^2
    \right\|_{C_tC_x^1}
    \|\phi_{(r)}^2\|_{L_x^2}
    \notag\\
    &\lesssim
    \ell^{-3}(\lambda r)^{-1}
    \|\phi_{(r)}\|_{L_x^4}^2
    \notag\\
    &\lesssim
    \ell^{-3}(\lambda r)^{-1}r^{-\frac12}.
    \label{eq:osc2-estimate}
\end{align}

For $R_{osc,3}$, we have 
\begin{align}
    &\|R_{osc,3}\|_{C_t\dot H_x^{-s}}
    \notag\\
    &\leq
    \left\|
    \left(
    P_{\leq\tau}
    \bigl(\rho_q^{-1}A_q^2\bigr)
    P_{\leq\tau}(\phi_{(r)}^2)
    \cos\bigl(4\pi\sigma(x+\mu t)\bigr)
    \right)
    \right\|_{C_t\dot H_x^{-s}}
    \notag\\
    &\quad+
    \left\|
    \left(
    P_{>\tau}
    \bigl(\rho_q^{-1}A_q^2\bigr)
    P_{\leq\tau}(\phi_{(r)}^2)
    \cos\bigl(4\pi\sigma(x+\mu t)\bigr)
    \right)
    \right\|_{C_t\dot H_x^{-s}}
    \notag\\
    &\quad+
    \left\|
    \left(
    \rho_q^{-1}A_q^2
    P_{>\tau}(\phi_{(r)}^2)
    \cos\bigl(4\pi\sigma(x+\mu t)\bigr)
    \right)
    \right\|_{C_t\dot H_x^{-s}}
    \notag\\
    &\lesssim
    \sigma^{-s}
    \left\|
    P_{\leq\tau}
    \bigl(\rho_q^{-1}A_q^2\bigr)
    \right\|_{C_{t,x}}
    \left\|
    P_{\leq\tau}(\phi_{(r)}^2)
    \right\|_{L_x^2}
    \notag\\
    &\quad+
    \left\|
    P_{>\tau}
    \bigl(\rho_q^{-1}A_q^2\bigr)
    \right\|_{C_{t,x}}
    \left\|
    P_{\leq\tau}(\phi_{(r)}^2)
    \right\|_{L_x^1}
    \notag\\
    &\quad+
    \left\|
    \rho_q^{-1}A_q^2
    \right\|_{C_{t,x}}
    \left\|
    P_{>\tau}(\phi_{(r)}^2)
    \right\|_{L_x^1}
    \notag\\
    &\lesssim
    \sigma^{-s}
    \left\|
    \rho_q^{-1}A_q^2
    \right\|_{C_{t,x}}
    \|\phi_{(r)}\|_{L_x^4}^2
    \notag\\
    &\quad+
    \tau^{-1}
    \left\|
    \partial_x
    \bigl(\rho_q^{-1}A_q^2\bigr)
    \right\|_{C_{t,x}}
    \|\phi_{(r)}\|_{L_x^2}^2
    \notag\\
    &\quad+
    \tau^{-1}
    \left\|
    \rho_q^{-1}A_q^2
    \right\|_{C_{t,x}}
    \|\phi_{(r)}\|_{L_x^2}
    \|\partial_x\phi_{(r)}\|_{L_x^2}
    \notag\\
    &\lesssim
    \ell^{-2}\sigma^{-s}r^{-\frac12}
    +
    \tau^{-1}\ell^{-3}
    +
    \tau^{-1}\ell^{-2}\lambda. 
    \label{eq:osc3-estimate}
\end{align}

In the next stage, we estimate the linear error
\begin{align}
    R_{lin}
    =
    R_{lin,1}
    +
    R_{lin,2}
    +
    R_{lin,3},
\end{align}
where
\begin{align*}
R_{lin,1}
&=
\mathcal{R}\partial_t
\left(
w_{q+1}^{(p)}
+
w_{q+1}^{(c)}
\right),
\\
R_{lin,2}
&=
-\mathcal{R}\partial_{xx}
\Big(
\rho_q^{-1} w_{q+1}
+
(\rho_{q+1}^{-1}-\rho_q^{-1})m_q
+
(\rho_{q+1}^{-1}-\rho_q^{-1})w_{q+1}
\Big),
\\
R_{lin,3}
&=
\mathcal{R}\partial_x
\Big(
2\rho_{q+1}^{-1}m_q w_{q+1}
+
(\rho_{q+1}^{-1}-\rho_q^{-1})m_q^2
\Big).
\end{align*}

For $R_{lin,1}$, we obtain that 
\begin{align}
    &\|R_{lin,1}\|_{C_t\dot H_x^{-s}}
    \notag\\
    &=
    \left\|
    \mathcal R\partial_t
    \left(
    P_{\leq\tau}(A_q)
    P_{\leq\tau}(\phi_{(r)})
    \cos\bigl(2\pi\sigma(x+\mu t)\bigr)
    \right)
    \right\|_{C_t\dot H_x^{-s}}
    \notag\\
    &\lesssim
    \sigma^{-s-1}
    \left\|
    \partial_tP_{\leq\tau}(A_q)
    \right\|_{C_{t,x}}
    \left\|
    P_{\leq\tau}(\phi_{(r)})
    \right\|_{L_x^2}
    \notag\\
    &\quad+
    \mu\sigma^{-s}
    \left\|
    P_{\leq\tau}(A_q)
    \right\|_{C_{t,x}}
    \left\|
    P_{\leq\tau}(\phi_{(r)})
    \right\|_{L_x^2}
    \notag\\
    &\lesssim
    \sigma^{-s-1}
    \|\partial_tA_q\|_{C_{t,x}}
    \|\phi_{(r)}\|_{L_x^2}
    +
    \mu\sigma^{-s}
    \|A_q\|_{C_{t,x}}
    \|\phi_{(r)}\|_{L_x^2}
    \notag\\
    &\lesssim
    \sigma^{-s-1}\ell^{-2}
    +
    \mu\sigma^{-s}\ell^{-1}
    \lesssim \mu\sigma^{-s}\ell^{-1}.
    \label{eq:lin1-Hs}
\end{align}
For $R_{lin,2}$, by using embedding theorem and $s>1$, we have  
 \begin{align}
    &\|R_{lin,2}\|_{C_t\dot H_x^{-s}}
    \notag\\
    &=
    \Bigl\|
    \partial_x
    \Bigl(
    \rho_q^{-1}w_{q+1}
    +
    (\rho_{q+1}^{-1}-\rho_q^{-1})m_q+
    (\rho_{q+1}^{-1}-\rho_q^{-1})w_{q+1}
    \Bigr)
    \Bigr\|_{C_t\dot H_x^{-s}}
    \notag\\
    &\lesssim
    \Bigl\|
    \partial_x
    \bigl(\rho_q^{-1}w_{q+1}\bigr)
    \Bigr\|_{C_t\dot H_x^{-s}}
    +
    \|\rho_{q+1}^{-1}-\rho_q^{-1}\|_{C_{t,x}}
    \Bigl(
    \|m_q\|_{C_tL_x^{2}}
    +
    \|w_{q+1}\|_{C_tL_x^2}
    \Bigr)
    \notag\\
    &\lesssim
    \sigma^{1-s}\ell^{-1}
    +
    \tau^{-1}\ell^{-2}
    +
    \ell^{-2}\mu^{-1}.
    \label{eq:lin2-Hs}
\end{align}
where we give a brief calculation of 
$
\Bigl\|
    \partial_x
    \bigl(\rho_q^{-1}w_{q+1}\bigr)
    \Bigr\|_{C_t\dot H_x^{-s}}
$ as 
\begin{align}
\left\|
\partial_x
\left(
\rho_q^{-1}w_{q+1}
\right)
\right\|_{C_t\dot H_x^{-s}}
&\leq
\left\|
\partial_x
\left(
P_{\leq \tau}(\rho_q^{-1})\,w_{q+1}
\right)
\right\|_{C_t\dot H_x^{-s}}
+
\left\|
\partial_x
\left(
P_{> \tau}(\rho_q^{-1})\,w_{q+1}
\right)
\right\|_{C_t\dot H_x^{-s}}
\notag\\
&\lesssim
\sigma^{1-s}
\left\|
P_{\leq \tau}(\rho_q^{-1})\,w_{q+1}
\right\|_{C_tL_x^2}
+
\left\|
P_{> \tau}(\rho_q^{-1})\,w_{q+1}
\right\|_{C_tL_x^2}
\notag\\
&\lesssim
\sigma^{1-s}
\|\rho_q^{-1}\|_{C_{t,x}}
\|w_{q+1}\|_{C_tL_x^2}
+
\left\|
P_{> \tau}(\rho_q^{-1})
\right\|_{C_{t,x}}
\|w_{q+1}\|_{C_tL_x^2}
\notag\\
&\lesssim
\sigma^{1-s}\ell^{-1}
+
\tau^{-1}
\ell^{-2}.
\label{est-rho-inv-w}
\end{align}

Similarly, we can get 
\begin{align}
    &\|R_{lin,3}\|_{C_t\dot H_x^{-s}}
    \notag\\
    &=
    \Bigl\|
    \mathcal R\partial_x
    \Bigl(
    2\rho_{q+1}^{-1}m_qw_{q+1}
    +
    (\rho_{q+1}^{-1}-\rho_q^{-1})m_q^2
    \Bigr)
    \Bigr\|_{C_t\dot H_x^{-s}}
    \notag\\
    &\lesssim
    \|\rho_{q+1}^{-1}m_qw_{q+1}\|_{C_tL_x^1}
    +
    \|(\rho_{q+1}^{-1}-\rho_q^{-1})
    m_q^2\|_{C_tL_x^1}
    \notag\\
    &\lesssim
    \|\rho_{q+1}^{-1}\|_{C_{t,x}}
    \|m_q\|_{C_{t,x}}
    \|w_{q+1}\|_{C_tL_x^1}
    \notag\\
    &\quad+
    \|\rho_{q+1}^{-1}-\rho_q^{-1}\|_{C_{t,x}}
    \|m_q\|_{C_tL_x^2}^2
    \notag\\
    &\lesssim
    \ell^{-2}r^{\frac12}
    +
    \mu^{-1}\ell^{-3}r^{-\frac12}
    \lesssim \ell^{-2}r^{\frac12}.
    \label{eq:lin3-Hs}
\end{align}

Finally, for the corrector error and the pressure error, we can calculate by using H\"older inequality
\begin{align}
    &\|R_{cor}\|_{C_t\dot H_x^{-s}}
    \notag\\
    &=
    \Bigl\|
    \mathcal R\partial_x
    \Bigl(
    \rho_{q}^{-1}w_{q+1}^{(c)}w_{q+1}
    +
    \rho_q^{-1}w_{q+1}^{(p)}w_{q+1}^{(c)}
    \Bigr)
    \Bigr\|_{C_t\dot H_x^{-s}}
    \notag\\
    &\lesssim
    \|\rho_{q}^{-1}w_{q+1}^{(c)}w_{q+1}\|_{C_tL_x^1}
    +
    \|\rho_q^{-1}w_{q+1}^{(p)}w_{q+1}^{(c)}\|_{C_tL_x^1}
    \notag\\
    &\lesssim
    \|\rho_{q}^{-1}\|_{C_{t,x}}
    \|w_{q+1}^{(c)}\|_{C_tL_x^{\infty}}
    \|w_{q+1}\|_{C_tL_x^1}
    \notag\\
    &\quad+
    \|\rho_q^{-1}\|_{C_{t,x}}
    \|w_{q+1}^{(p)}\|_{C_tL_x^{1}}
    \|w_{q+1}^{(c)}\|_{C_tL_x^{\infty}}
    \notag\\
    &\lesssim
    \tau^{-1}\ell^{-2}\lambda r^{-1},
    \label{eq:cor-Hs}
\end{align}
and 
\begin{align}
    &\|R_{pre}\|_{C_t\dot H_x^{-s}}
    =
    \Bigl\|
    \mathcal R\partial_x
    \Bigl(
    P(\rho_{q+1})-P(\rho_q)
    \Bigr)
    \Bigr\|_{C_t\dot H_x^{-s}}
    \notag\\
    &\lesssim
    \|P(\rho_{q+1})-P(\rho_q)\|_{C_tL_x^1}
    \notag\\
    &\lesssim
    \|P'\|_{L^\infty}
    \|\rho_{q+1}-\rho_q\|_{C_tL_x^1}
    \notag\\
    &\lesssim
    \|P'\|_{L^\infty}
    \|z_{q+1}\|_{C_{t,x}}
    \notag\\
    &\lesssim
    \mu^{-1}\ell^{-1}r^{-\frac12}.
    \label{eq:pre-Hs}
\end{align}

This completes the proof.
\end{proof}

\subsection{Proof of main iteration Lemma}

For \eqref{eq1:rho-positive-q}--\eqref{eq1:rho-m-CN-q}, we can obtain from
\eqref{rhoq1-bdd.1}--\eqref{3.43}.

By using Lemma \ref{lemma:supp} and \ref{lem:stress-estimates}, we can get \eqref{eq1:Rq-small}, \eqref{eq1:time-support-ns-q}--\eqref{item:ns-w-besov}.

For \eqref{eq1:Rq-CN}, we can get by using Lemma \ref{prop:momentum-density-estimates} 
\begin{align}
\|R_{q+1}\|_{C_{t,x}^N}
&\lesssim
\|w_{q+1}\|_{C_{t,x}^{N+1}}
+\|\rho_{q+1}^{-1}m_{q+1}\|_{C_{t,x}^{N+1}}
\notag\\
&\quad+
\|\rho_q^{-1}m_q\|_{C_{t,x}^{N+1}}
+\|\rho_{q+1}^{-1}m_{q+1}^2\|_{C_{t,x}^N}
\notag\\
&\quad+
\|\rho_q^{-1}m_q^2\|_{C_{t,x}^N}
+\|R_q\|_{C_{t,x}^N}
\notag\\
&\quad+
\|p(\rho_{q+1})-p(\rho_q)\|_{C_{t,x}^N}
\notag\\
&\lesssim
\ell^{-1}(\sigma\mu)^{N+1}r^{-\frac12}
\notag\\
&\quad+
\lambda_{q+1}^{6(K+1)(N+1)}
\left(
\lambda_q^{6(K+1)}
+\ell^{-1}r^{-\frac12}
\right)
\notag\\
&\quad+
\lambda_{q+1}^{6(K+1)N}
\left(
\lambda_q^{6(K+1)}
+\ell^{-1}r^{-\frac12}
\right)^2
\notag\\
&\quad+
\lambda_q^{12(K+1)(N+1)}
+\lambda_{q+1}^{6(K+1)N}
\notag\\
&\lesssim
\lambda_{q+1}^{12(K+1)(N+1)}.
\end{align}
where $1\leq N\leq 5$. 

It remains to verify \eqref{eq1:Rq-CN} for $N=6$.
By the Leibniz rule and 
\eqref{mag amp estimates}, 
we have 
\[
    \|\partial_t w_{q+1}\|_{C^6_{t,x}}
    \lesssim \ell^{-1}(\sigma\mu)^7r^{-\frac12}.
\]

For $i=q,q+1$ and
$0\leq j\leq6$, spatial frequency localization gives
\[
    \|\partial_xm_i\|_{C^j_{t,x}}
    +\|\partial_x\rho_i\|_{C^j_{t,x}}
    \lesssim \lambda_i^5
    \bigl(\|m_i\|_{C^j_{t,x}}+\|\rho_i\|_{C^j_{t,x}}\bigr).
\]
Also, we have 
\begin{align*}
    \|\partial_x(\rho_i^{-1})\|_{C^j_{t,x}}
    &= \|\rho_i^{-2}\partial_x\rho_i\|_{C^j_{t,x}}\\
    &\lesssim
    \|\rho_i^{-2}\|_{C_{t,x}}\|\partial_x\rho_i\|_{C^j_{t,x}}
    +
    \|\rho_i^{-2}\|_{C^j_{t,x}}\|\partial_x\rho_i\|_{C_{t,x}}\\
    &\lesssim
    \|\partial_x\rho_i\|_{C^j_{t,x}}
    +\|\rho_i\|_{C^j_{t,x}}\|\partial_x\rho_i\|_{C_{t,x}}\\
    &\lesssim \lambda_i^5\|\rho_i\|_{C^j_{t,x}}.
\end{align*}
Thus, by \eqref{eq:1d-stress-decomposition},
\[
    \|R_{q+1}\|_{C^6_{t,x}} 
    \lesssim \lambda_{q+1}^{84(K+1)}.
\]

For \eqref{item:prop-w-nonlinearity}, we can calculate as 
\begin{align}
\left\|
\rho_{q}^{-1}w_{q+1}^{2}
\right\|_{C_t\Hs}
&\leq
\left\|
\rho_{q}^{-1}w_{q+1}^{2}-R_q
\right\|_{C_t\Hs}
+
\|R_q\|_{C_t\Hs}
\notag\\
&\quad \lesssim
\|R_{\mathrm{osc}}\|_{C_t\Hs}
+
\|R_{\mathrm{cor}}\|_{C_t\Hs}
+
\|R_q\|_{C_t\Hs}
\notag\\
&\quad\lesssim
\delta_{q+2}+\delta_{q+1}
\lesssim\delta_{q+1}.
\end{align}
and 
\begin{align}
&\left\|
\rho_{q}^{-1}P_Mm_q\,w_{q+1}
\right\|_{C_t\Hs}
+
\left\|
\rho_{q}^{-1}w_{q+1}\,P_Mm_q
\right\|_{C_t\Hs}
\notag\\
&\quad\leq
\left\|
\rho_{q}^{-1}P_Mm_q\,w_{q+1}
\right\|_{C_tL^1_x}
+
\left\|
\rho_{q}^{-1}w_{q+1}\,P_Mm_q
\right\|_{C_tL^1_x}
\notag\\
&\quad\lesssim
\left\|\rho_{q}^{-1} \right\|_{C_tL^{\infty}_x}
\left\|P_Mm_q \right\|_{C_tL^{\infty}_x}
\left\|w_{q+1}\right\|_{C_tL^{1}_x}
\lesssim \ell^{-2}r^{\frac12} \lesssim \delta_{q+2}.
\end{align}
Thus, we get \eqref{item:prop-w-nonlinearity}. 

\section{Flexibility Part: Proof of the Non-uniqueness Result}  \label{Sec-Proof-Main}

We are now in stage to prove the non-uniqueness results,
i.e. Theorems  \ref{Thm-Nonuniq-CNS}.
\medskip

\paragraph{\bf Proof of Theorem \ref{Thm-Nonuniq-CNS}}
\paragraph{\bf Step 1: constructing the approximate solutions and their limits.}

First, we verify the starting step. Choose
$C_1<\bar\rho<C_2$ and a nonzero
$\vartheta\in C_c^\infty((T/4,3T/4))$ such that
\begin{equation}\label{eq5.1}
 \varepsilon\|\vartheta\|_{C_t}
 <\frac12\min\{\bar\rho-C_1,C_2-\bar\rho\}.
\end{equation}
For every $j\ge1$, let
\begin{equation}\label{eq5.2}
 \rho_0^{(j)}(t,x)=\bar\rho-\varepsilon2^{-j}\vartheta(t)\cos x,
 \qquad
 m_0^{(j)}(t,x)=\varepsilon2^{-j}\vartheta'(t)\sin x.
\end{equation}
By directed calculation, we have
\begin{align}
 \partial_t\rho_0^{(j)}+\partial_xm_0^{(j)}
 &=-\varepsilon2^{-j}\vartheta'(t)\cos x
   +\varepsilon2^{-j}\vartheta'(t)\cos x=0,\label{eq5.3}\\
 \int_{\mathbb T}m_0^{(j)}(t,x)\,dx&=0,\qquad
 \int_{\mathbb T}\rho_0^{(j)}(t,x)\,dx=2\pi\bar\rho.
 \label{eq5.4}
\end{align}
Define
\begin{equation}\label{eq5.5}
 \begin{aligned}
 R_0^{(j)}=\mathcal R\bigl(&\partial_tm_0^{(j)}
 -\partial_{xx}((\rho_0^{(j)})^{-1}m_0^{(j)})\\
 &+\partial_x((\rho_0^{(j)})^{-1}(m_0^{(j)})^2)
 +\partial_xP(\rho_0^{(j)})\bigr).
 \end{aligned}
\end{equation}
Therefore, \eqref{eq5.2} and \eqref{eq5.5} satisfy the Navier-Stokes-Reynolds system:
\begin{equation}\label{eq5.6}
 \begin{cases}
 \partial_t\rho_0^{(j)}+\partial_xm_0^{(j)}=0,\\
 \partial_tm_0^{(j)}-\partial_{xx}((\rho_0^{(j)})^{-1}m_0^{(j)})
 +\partial_x((\rho_0^{(j)})^{-1}(m_0^{(j)})^2)
 +\partial_xP(\rho_0^{(j)})=\partial_xR_0^{(j)}.
 \end{cases}
\end{equation}
Moreover, we have
$$
 \begin{gathered}
 \rho_0^{(j)}=\bar\rho,\qquad m_0^{(j)}=R_0^{(j)}=0
 \quad\text{on }[0,T/4]\times\mathbb T,\\
 \operatorname{supp}\widehat m_0^{(j)}
 \cup\operatorname{supp}\widehat{(\rho_0^{(j)}-\bar\rho)}
 \subset\{-1,1\}.
 \end{gathered}
$$

For sufficiently large $a$, using \eqref{eq5.1}, it follows that the density and Reynolds stress are bounded at level:
$$
 C_1+\lambda_0^{-\beta}\le\rho_0^{(j)}
 \le C_2-\lambda_0^{-\beta},\qquad
 \|R_0^{(j)}\|_{C_t\dot H_x^{-s}}
 \lesssim\delta_1=a^{\beta b}.
$$
The $C^N_{t,x}$ estimates can be obtained in the same way whenever
those derivatives exist, as required by the applicability of Lemma \ref{lem:iteration-ns}.

Then, using Lemma \ref{lem:iteration-ns}, we obtain a sequence of relaxed solutions $(\rho_q,m_q,R_q)$ with
\begin{equation}\label{eq5.7}
 \begin{cases}
 \partial_t\rho_q+\partial_xm_q=0,\\
 \partial_tm_q-\partial_{xx}(\rho_q^{-1}m_q)
 +\partial_x(\rho_q^{-1}m_q^2)+\partial_xP(\rho_q)=\partial_xR_q,
 \end{cases}
\end{equation}
and
$$
 \begin{gathered}
 C_1+\lambda_q^{-\beta}\le\rho_q\le C_2-\lambda_q^{-\beta},
 \qquad\|R_q\|_{C_t\dot H_x^{-s}}\lesssim\delta_{q+1},\\
 w_{q+1}=m_{q+1}-m_q,\qquad
 z_{q+1}=\rho_{q+1}-\rho_q
 =-\int_0^t\partial_xw_{q+1}(u,x)\,du.
 \end{gathered}
$$
Using \eqref{s-2.4} and Proposition \ref{prop:momentum-density-estimates}, we have
\begin{align}
 &\sum_{q\ge0}\bigl(
 \|\rho_{q+1}-\rho_q\|_{C_tC_x^\alpha}
 +\|m_{q+1}-m_q\|_{C_tB_{\infty,1}^{-\theta}}
 + \|m_{q+1}-m_q\|_{C_tL_x ^{2-\zeta}}\bigr)\notag\\
 &\qquad\lesssim\sum_{q\ge0}\delta_{q+2}
 =a^{3\beta b}\sum_{q\ge0}a^{-2\beta b^{q+2}}
 \le\frac{a^{3\beta b-2\beta b^2}}{1-a^{-2\beta}}<\infty.
 \label{eq5.8}
\end{align}
In particular, there exist $\rho$ and $m$ such that
\begin{equation}\label{eq5.9}
 \begin{aligned}
 \rho_q&\longrightarrow\rho
       &&\text{in }C_tC_x^\alpha,\\
 m_q&\longrightarrow m
       &&\text{in }C_tB_{\infty,1}^{-\theta} \cap C_t L_x^{2-\zeta}.
 \end{aligned}
\end{equation}
Consequently,
\begin{equation}\label{eq5.10}
 C_1\le\rho\le C_2,\qquad
 \rho\in C_tC_x^\alpha,\qquad
 m\in C_tB_{\infty,1}^{-\theta} \cap  C_t L_x^{2-\zeta}.
\end{equation}
We also give the following estimate which will be used latter:
\begin{equation}\label{eq5.11}
  \|\rho_q^{-1}-\rho^{-1}\|_{C_tC_x^\alpha}
 \longrightarrow0,\text{ as }q\rightarrow\infty,
\end{equation}
which together with \eqref{eq5.9} gives that
\begin{align}
    u_q:=\rho_q^{-1}m_q\longrightarrow u:=\rho^{-1}m\qquad\text{in }C_tB_{\infty,1}^{-\theta}\cap C_t L_x^{2-\zeta}.
\end{align}

Additionally, by integrating the continuity equation over $\mathbb T$ gives
$$
 \int_{\mathbb T}\rho_q(t,x)\,dx=
 \int_{\mathbb T}\rho(t,x)\,dx.
$$
Also, every momentum perturbation has zero mean, so that
$$
 \int_{\mathbb T}m_q(t,x)\,dx=0,\qquad\langle m(t),1\rangle=0.
$$
For the temporal support, using $T_{q} := T_{q-1} - \ell_{q-1} $ 
and $T_0 = T/4$ yields
\begin{align*}
 T_q\ge T_0-\sum_{k=0}^{q-1}\delta_{k+2}^{1/2}\ge\frac T4-a^{3\beta b/2}\sum_{k\ge0}a^{-\beta b^{k+2}}
 \ge\frac T4-\frac{a^{3\beta b/2-\beta b^2}}{1-a^{-\beta}}.
\end{align*}
Taking $a$ sufficiently large, we obtain
\begin{equation}\label{eq5.13}
 \rho_q=\bar\rho,\quad m_q=R_q=0,
 \qquad\rho=\bar\rho,\quad m=0
 \quad\text{on }[0,T/8]\times\mathbb T.
\end{equation}

\paragraph{\bf Step 2: verifying the nonlinear products and their limits.}
By the property of Fourier support separation, we can get 
\begin{align}
P_{M_j}m_q
=
\begin{cases}
w_j, & 0\leq j\leq q,\\[2mm]
0, & j>q,
\end{cases}
\end{align}
where $M_j$ is a dyadic frequency corresponding to the frequency shell of $w_j$.
Since $s>1/2$, using the embedding $L^1(\mathbb T)\subset\dot H^{-s}(\mathbb T)$, H\"older's inequality and Lemma \ref{lem:iteration-ns}, we have 
\begin{align}
&\sum_{M_j,M_{j'}}
\left\|
\rho_n^{-1}P_{M_j}m_n\,P_{M_{j'}}m_n
\right\|_{C_t\Hs}
\notag\\
&\quad=
\sum_{q,q'=0}^{n}
\left\|
\rho_n^{-1}w_qw_{q'}
\right\|_{C_t\Hs}
\notag\\
&\quad=
\left\|\rho_n^{-1}w_0^2\right\|_{C_t\Hs}
+
\sum_{q=1}^{n}
\left\|\rho_n^{-1}w_q^2\right\|_{C_t\Hs}
+
\sum_{q=1}^{n}
\sum_{0\leq q'<q}
\Big(
\left\|\rho_n^{-1}w_qw_{q'}\right\|_{C_t\Hs}
+
\left\|\rho_n^{-1}w_{q'}w_q\right\|_{C_t\Hs}
\Big)
\notag\\
&\quad\lesssim
\|w_0^2\|_{C_t\Hs}
+
\sum_{q=1}^{\infty}\delta_q
<\infty.
\label{5.37}
\end{align}
where $M_j,M_j'$ range over dyadic integers. Thus the follow definition makes sense:
\begin{equation}\label{5.38}
  \rho^{-1} m^2:= \sum_{M_j,M_{j'}} \rho _q^{-1} P_{M_j} m_q\,P_{M_{j'}}m_q
 \quad\text{in }C_t\dot H_x^{-s}.
\end{equation}

% Furthermore, since \eqref{5.37} and \eqref{5.38}, it follows that
% \begin{equation}\label{5.39}
%  \lim_{q\to\infty}m_q^2
%  =\lim_{q\to\infty}(P_{\le N_q}m)^2
%  =m^2\quad\text{in }C_t\dot H_x^{-s},
% \end{equation}
% Then by using \eqref{eq5.11}, we have
% \begin{align}
%     u^2_q:=\rho_q^{-1}m^2_q\longrightarrow u^2:=\rho^{-1}m^2\qquad\text{in }C_t\dot H^{-s}_x.
% \end{align}

\paragraph{\bf Step 3: verifying the equations and obtaining infinitely many solutions.}

One may check that such $(\rho ,m)$ is a weak solution to the 1-D compressible Navier-Stokes equations by definition.

Finally, we restore the superscript $(j)$. For every $j\ge1$, choose
$a$ sufficiently large so that the preceding estimates hold and
\begin{equation}\label{5.63}
 \begin{aligned}
 \|m^{(j)}-m_0^{(j)}\|_{C_tB_{\infty,1}^{-\theta}\cap C_t L_x^{2-\zeta}}
 &\le\sum_{q\ge0}\|w_{q+1}^{(j)}\|_{C_tB_{\infty,1}^{-\theta}\cap C_t L_x^{2-\zeta}}\\
 &\lesssim\sum_{q\ge0}\delta_{q+2}\\
 &\le\frac{\varepsilon2^{-j}}8
           \|f'(t)\sin x\|_{C_tB_{\infty,1}^{-\theta}\cap C_t L_x^{2-\zeta}}.
 \end{aligned}
\end{equation}
This is possible because the right-hand side of \eqref{eq5.8}
tends to zero as $a\to\infty$. The choice of $a$ may depend on $j$;
the initial data do not.
For $j<k$, we have
\begin{align}
 \|m^{(j)}-m^{(k)}\|_{C_tB_{\infty,1}^{-\theta}\cap C_t L_x^{2-\zeta}}
 &\ge\|m_0^{(j)}-m_0^{(k)}\|_{C_tB_{\infty,1}^{-\theta}\cap C_t L_x^{2-\zeta}}\notag\\
 &\quad-\|m^{(j)}-m_0^{(j)}\|_{C_tB_{\infty,1}^{-\theta}\cap C_t L_x^{2-\zeta}}
       -\|m^{(k)}-m_0^{(k)}\|_{C_tB_{\infty,1}^{-\theta}\cap C_t L_x^{2-\zeta}}\notag\\
 &\ge\varepsilon\left(
       2^{-j}-2^{-k}-\frac{2^{-j}+2^{-k}}8\right)
       \|f'(t)\sin x\|_{C_tB_{\infty,1}^{-\theta}\cap C_t L_x^{2-\zeta}}\notag\\
 &\ge\frac5{16}\varepsilon2^{-j}
       \|f'(t)\sin x\|_{C_tB_{\infty,1}^{-\theta}\cap C_t L_x^{2-\zeta}}>0.
 \label{5.64}
\end{align}
The last inequality uses $2^{-k}\le2^{-j-1}$ and $f'\not\equiv0$.
Thus the solutions are pairwise different and have the same initial
data $(\bar\rho,0)$, that is, we have done.
\hfill$\square$
\medskip

\section{Rigidity Part: Uniqueness}\label{sec-uniqueness}
 Due to the low regularity, we cannot directly perform energy estimates on \eqref{eq:1d-compressible-NS-constant-viscosity}. Inspired by \cite{Hoff_siam_1996, Chen_Hu_Nguyen_CalcVarPDE_2024}, we choose a suitable linearized system to approximate \eqref{eq:1d-compressible-NS-constant-viscosity} but with higher regularity. More precisely, we prove that every weak solutions $(\varrho,\mathfrak{m})$ defined as in Definition \ref{Def-Weak-Sol-2} to the 1-D CNS \eqref{eq:1d-compressible-NS-constant-viscosity} will improve the regularity, that is, the following Lemma \ref{lem:regularity}.
\begin{lemma}\label{lem:regularity}
    Every weak solution $(\varrho,\mathfrak{m})$ defined as in Definition \ref{Def-Weak-Sol-2} to the 1-D CNS \eqref{eq:1d-compressible-NS-constant-viscosity} will additionally satisfy
    \begin{align}
        \mathfrak{u}\in L^2\left(0,T;H^1(\mathbb{T})\right).
    \end{align}
\end{lemma}
\begin{proof}To begin with, we consider the weak solution $(\varrho,\mathfrak{m})$ in $[0,T]\times\mathbb{T}$ with
\begin{align*}
    0<C_1\leq\varrho(t,x)\leq C_2<\infty.
\end{align*}
    Since we do not have enough regularity to the weak solutions $(\varrho,\mathfrak{m})$. We consider the linearized system reads
    \begin{equation}\label{eq:linear}
   \left\{
   \begin{aligned}         &\partial_t(\varrho\mathcal{V})+\partial_x(\mathfrak{m}\mathcal{V})-\partial_{xx}\mathcal{V}+\partial_xp(\varrho)=0,\\
   &(\varrho\mathcal{V})(0,x)=\mathfrak{m}_0(x).
   \end{aligned}
   \right.
    \end{equation}
    Note that for any smooth periodic function $\chi(x)\in C^{\infty}(\mathbb{T})$, by using the conservation law of mass $\eqref{eq:1d-compressible-NS-constant-viscosity}_1$, H\"older inequality and integration by part we have 
    \begin{align}\label{lipschtiz}
        \left|\frac{d}{dt}\int_{\mathbb{T}}\varrho(t,x)\chi(x)dx\right|\leq\left\|\mathfrak{m}(t,\cdot)\right\|_{L^2(\mathbb{T})}\left\|\partial_x\chi\right\|_{L^2(\mathbb{T})}\leq C,
    \end{align}
    which implies that $\int_{\mathbb{T}}\varrho(t,x)\chi(x)dx$ is time-Lipschtiz.

    Now we use Galerkin method to construct a weak solution to \eqref{eq:linear}. Set
    \begin{align*}
        e_0:=\frac{1}{\sqrt{2\pi}},\quad e_k^c:=\frac{{\rm cos}kx}{\sqrt{\pi}},\quad e_k^s:=\frac{{\rm sin}kx}{\sqrt{\pi}},\quad k\geq1.
    \end{align*}
    Then we define 
    \begin{align*}
        V_N(\mathbb{T}):={\rm span}\left\{e_0,e_k^c,e_k^s:1\leq k\leq N\right\}\subset C^{\infty}(\mathbb{T})\subset L^2(\mathbb{T}),
    \end{align*}
    and the orthogonal projection
    \begin{align*}
        &\mathcal{P}_N:L^2(\mathbb{T})\rightarrow V_N(\mathbb{T}),\quad\mathcal{P}_Nf:=\langle f,e_0\rangle e_0+\sum_{k=1}^N\left(\langle f,e_k^c\rangle e_k^c+\langle f,e_k^s\rangle e_k^s\right).
    \end{align*}
    Then we have the approximate system to \eqref{eq:linear} as follows
    \begin{equation}\label{eq:Galerkin}
        \left\{
        \begin{aligned}
            &\int_{\mathbb{T}}\partial_t\left(\varrho\mathcal{V}_N\right)edx-\int_{\mathbb{T}}\left(\mathfrak{m}\mathcal{V}_N\partial_xe-\partial_x\mathcal{V}_N\partial_xe+p(\varrho)\partial_xe\right)dx=0,\\
            &\mathcal{V}_N(0)=\mathcal{P}_N\mathfrak{u}_0,
        \end{aligned}
        \right.
    \end{equation}
    where $e\in V_N(\mathbb{T})$ is the test function and $\mathcal{V}_N\in V_N(\mathbb{T})$ is the approximate solutions. We still need to check that the system $\eqref{eq:Galerkin}$ is solvable.  More precisely, denote
    \begin{align*}
        \mathcal{V}_N=\sum_{j=1}^{2N+1}v_je_j\quad\text{and}\quad (M_N(t))_{kl}:=\int_{\mathbb{T}}\varrho(t,x)e_k(x)e_l(x)dx,
    \end{align*}
    where
    \begin{align*}
        e_j=\left\{\begin{aligned}
            &e_0,\quad j=1,\\
            &e_{j-1}^c,\quad 2\leq j\leq N+1,\\
            &e_{j-N}^s,\quad N+2\leq j\leq 2N+1.
        \end{aligned}
        \right.
    \end{align*}
By using $C_1<\varrho(t,x)$ and the orthogonality of $\{e_j\}_{j=1}^{2N+1}$, we have
\begin{align*}
\xi^{{\rm T}} M_N(t)\xi
&=\sum_{k,l=1}^{2N+1}\xi_k\xi_l
  \int_{\mathbb T}\rho(t,x)e_k(x)e_l(x)\,dx\\
&=\int_{\mathbb T}\rho(t,x)
  \left(\sum_{k=1}^{2N+1}\xi_ke_k(x)\right)^2\,dx\\
&\ge C_1\int_{\mathbb T}
  \left(\sum_{k=1}^{2N+1}\xi_ke_k(x)\right)^2\,dx\\
&=C_1|\xi|^2.    
\end{align*}
which implies that $M_N(t)$ is uniform invertible and then $\eqref{eq:Galerkin}$ is solvable.  Note that the time-Lipschtiz condition \eqref{lipschtiz}, one can easily check the solvability of $\eqref{eq:Galerkin}$ by using standard ODE theory.

    Now we derive the energy estimates of the approximate solutions $\mathcal{V}_N$ which are independent of $N$. By using H\"older inequality and integration by parts, we have the following standard energy estimates
    \begin{equation}\label{ss2.6}
     \begin{aligned}
&\quad\frac{1}{2}\frac{d}{dt}\left\|\sqrt{\varrho}\mathcal{V}_N\right\|^2_{L^2(\mathbb{T})}+\left\|\partial_x\mathcal{V}_N\right\|_{L^2(\mathbb{T})}^2\\
            &\leq\left|\int_{\mathbb{T}}p(\varrho)\partial_x\mathcal{V}_Ndx\right|\\
            &\leq \frac{1}{2}\left\|\partial_x\mathcal{V}_N\right\|_{L^2(\mathbb{T})}^2+\frac{1}{2}\left\|p(\varrho)\right\|_{L^2(\mathbb{T})}^2\\
            &\leq \frac{1}{2}\left\|\partial_x\mathcal{V}_N\right\|_{L^2(\mathbb{T})}^2+\pi\max_{\theta\in [C_1,C_2]}\left|p(\theta)\right|^2,
     \end{aligned}
    \end{equation}
where we also use the mass conservation law $\partial_t\varrho+\partial_x\mathfrak{m}=0$ and the fact that
\begin{align*}
&\int_{\mathbb{T}}\partial_t\left(\varrho\mathcal{V}_N\right)\mathcal{V}_Ndx-\int_{\mathbb{T}}\mathfrak{m}\mathcal{V}_N\partial_x\mathcal{V}_Ndx\\
&=\int_{\mathbb{T}}\partial_t\varrho\mathcal{V}_N^2dx+\frac{1}{2}\int_{\mathbb{T}}\varrho\partial_t\left(\mathcal{V}_N^2\right)dx+\frac{1}{2}\int_{\mathbb{T}}\partial_x\mathfrak{m}\mathcal{V}_N^2dx\\
&=\int_{\mathbb{T}}\partial_t\varrho\mathcal{V}_N^2dx+\frac{1}{2}\frac{d}{dt}\left\|\sqrt{\varrho}\mathcal{V}_N\right\|^2_{L^2(\mathbb{T})}-\frac{1}{2}\int_{\mathbb{T}}\partial_t\varrho\mathcal{V}_N^2dx+\frac{1}{2}\int_{\mathbb{T}}\partial_x\mathfrak{m}\mathcal{V}_N^2dx\\
&=\frac{1}{2}\frac{d}{dt}\left\|\sqrt{\varrho}\mathcal{V}_N\right\|^2_{L^2(\mathbb{T})}+\frac{1}{2}\int_{\mathbb{T}}\left(\partial_t\varrho+\partial_x\mathfrak{m}\right)\mathcal{V}_N^2dx\\
&=\frac{1}{2}\frac{d}{dt}\left\|\sqrt{\varrho}\mathcal{V}_N\right\|^2_{L^2(\mathbb{T})}.
\end{align*}
Then integrating \eqref{ss2.6} form $0$ to $T$ and using \eqref{regular_unique} we have
\begin{equation}    \sup_{N}\left(\left\|\mathcal{V}_N\right\|_{L^{\infty}\left(0,T;L^2(\mathbb{T})\right)}+\left\|\partial_x\mathcal{V}_N\right\|_{L^2\left(0,T;L^2(\mathbb{T})\right)}\right)\leq C,
\end{equation}
where the constant $C$ is independent of $N$. Let us abuse the notation, we can find a subsequence $\{\mathcal{V}_N\}_{N=1}^{\infty}$ such that
\begin{equation}
    \left\{
    \begin{aligned}
        &\mathcal{V}_N\rightharpoonup \mathcal{V}\text{ weakly in } L^2\left(0,T;H^1(\mathbb{T})\right)\text{ as }N\rightarrow\infty\\
        &\mathcal{V}_N\overset{*}{\rightharpoonup} \mathcal{V}\text{ weakly * in } L^{\infty}\left(0,T;L^2(\mathbb{T})\right)\text{ as }N\rightarrow\infty,
    \end{aligned}
    \right.
\end{equation}
and one can easily check that $\mathcal{V}$ is the solution to \eqref{eq:linear}. Furthermore, by weak lower semi-continuity, we get
\begin{equation}\label{improve_regurlar}
    \mathcal{V}\in L^{\infty}\left(0,T;L^2(\mathbb{T})\right)\cap L^2\left(0,T;H^1(\mathbb{T})\right).
\end{equation}

We still need to prove that $\mathfrak{u}=\mathcal{V}$ a.e. in $(0,T)\times\mathbb{T}$. To this end, we set
\begin{align*}
    h:=\mathfrak{m}-\varrho\mathcal{V}.
\end{align*}
Taking into account Definition \ref{Def-Weak-Sol-2} and \eqref{eq:linear}, we have the following equations in the sense of distributional weak solutions similar to Definition \ref{Def-Weak-Sol-2}:
\begin{equation}\label{h_equation}
    \left\{
    \begin{aligned}
        &\partial_th+\partial_x(\mathfrak{u}h)-\partial_{xx}(\varrho^{-1}h)=0,\\
        &h(0,x)=0.
    \end{aligned}
    \right.
\end{equation}
We also define the inverse derivative operator as follows:
\begin{align}\label{inverse_divergence}
    \mathcal{R}f
    :=\partial_x^{-1}f
    :=\sum_{\xi\in\mathbb{Z}\setminus\{0\}}
    \frac{\widehat{f}(\xi)}{2\pi i \xi}
    e^{2\pi i \xi x}.
\end{align}
Note that $h$ is mean-free and we define $H:=\mathcal{R}h$, that is, it follows that
\begin{equation}\label{H_equation}
    \partial_tH=\partial_x\left(\varrho^{-1}\partial_xH\right)-\mathfrak{u}\partial_xH+\frac{1}{2\pi}\int_{\mathbb{T}}\mathfrak{u}\partial_xHdx,
\end{equation}
By using \eqref{improve_regurlar} we have
\begin{equation}
    H\in L^{\infty}\left(0,T;H^1(\mathbb{T})\right),\quad \partial_tH\in L^{\infty}\left(0,T;H^{-1}(\mathbb{T})\right).
\end{equation}
Moreover, by using the Lions--Magenes lemma (see for \cite[Chapter~I, Theorem~3.1]{Lions_Magenes_Springer_1972} and \cite[Chapter~III, Lemma~1.2]{Temam_AMS_2001}), we have
\begin{equation}
    H\in C\left([0,T];L^2(\mathbb{T})\right),
\end{equation}
which implies that $H(0)=0$ and $H$ is mean-free.

Multiplying \eqref{H_equation} by $H$ and integration by parts, using Young's inequality, Gagliardo-Nirenberg inequality and Sobolev embedding $H^1(\mathbb{T})\hookrightarrow L^{\infty}(\mathbb{T})$, we have
\begin{equation}
    \begin{aligned}
        &\quad\frac{1}{2}\frac{d}{dt}\left\|H(t)\right\|_{L^2(\mathbb{T})}^2+\frac{1}{C_2}\left\|\partial_xH\right\|_{L^2(\mathbb{T})}^2\\
        &\leq\left|\int_{\mathbb{T}}\mathfrak{u}H\partial_xHdx\right|\\
        &\leq C\left\|\mathfrak{u}\right\|_{L^2(\mathbb{T})}\left\|\partial_xH\right\|_{L^2(\mathbb{T})}\left\|H\right\|_{L^{\infty}(\mathbb{T})}\\
        &\leq C\left\|\mathfrak{u}\right\|_{L^2(\mathbb{T})}\left\|\partial_xH\right\|_{L^2(\mathbb{T})}^{\frac{3}{2}}\left\|H\right\|_{L^2(\mathbb{T})}^{\frac{1}{2}}\\
        &\leq\frac{1}{2C_2}\left\|\partial_xH\right\|_{L^2(\mathbb{T})}^2+C\left\|\mathfrak{u}\right\|_{L^2(\mathbb{T})}^4\left\|H\right\|_{L^2(\mathbb{T})}^2.
    \end{aligned}
\end{equation}
Finally, by using Gronwall's inequality and $H(0)=0$ again we have $H(t)\equiv0$. Consequently, it leads that $\mathfrak{u}=\mathcal{V}$ a.e. in $(0,T)\times\mathbb{T}$, that is, we obtain
\begin{align*}
    \mathfrak{u}\in L^2\left(0,T;H^1(\mathbb{T})\right).
\end{align*}
\end{proof}

\paragraph{\bf Proof of Theorem \ref{thm-unique-CNS}.}
To overcome the difficulty in handling the nonlinear terms within the low-regularity framework, We use Lagrangian coordinates to perform energy estimates, see for \cite{Danchin_SIAMJMathAnal_2026}.
\begin{proof}
    Assume that $(\varrho_1,\mathfrak{m}_1)$ and $(\varrho_2,\mathfrak{m}_2)$ are two weak solution defined as in Definition \ref{Def-Weak-Sol-2} to the 1-D CNS \eqref{eq:1d-compressible-NS-constant-viscosity}, and share the same initial datum $(\varrho_0,\mathfrak{m}_0)$. By using Lemma \ref{lem:regularity}, we have
    \begin{equation}\label{regular_u1u2}
        \mathfrak{u}_i:=\varrho_i^{-1}\mathfrak{m}_i\in L^2\left(0,T;H^1(\mathbb{T})\right),\quad i=1,2,
    \end{equation}
    and
    \begin{equation}\label{improve_weaksolution_u1u2}       \int_0^T\int_{\mathbb{T}}\mathfrak{m}_i\partial_t\psi+\left(\mathfrak{m}_i\mathfrak{u}_i+p(\varrho_i)-\partial_x\mathfrak{u}_i\right)\partial_x\psi dxdt+\int_{\mathbb{T}}\mathfrak{m}_0\psi(0,x)dx=0,\quad i=1,2.
    \end{equation}

    Since the regularity conditions \eqref{regular_u1u2} available to us may be insufficient to guarantee the uniqueness of the classical Lagrangian flow map, we introduce the following coordinate transformation:
    \begin{equation}\label{lagrangian}
        Y(t,x):=\Bar{\varrho}_0x+\mathcal{R}(\varrho-\Bar{\varrho}_0)(t,x)-\Bar{\mathfrak{m}}_0t,
    \end{equation}
    where 
    \begin{align*}
        \Bar{\varrho}_0:=\frac{1}{2\pi}\int_{\mathbb{T}}\varrho_0(x)dx,\quad\Bar{\mathfrak{m}}_0:=\frac{1}{2\pi}\int_{\mathbb{T}}\mathfrak{m}_0(x)dx.
    \end{align*}
    By directed calculation, we have
    \begin{align*}
        &\partial_tY=-\mathfrak{m},\quad\partial_xY=\varrho,\\
        &Y-\Bar{\varrho}_0x\in W^{1,\infty}\left(0,T;L^2(\mathbb{T})\right)\cap L^{\infty}\left(0,T;W^{1,\infty}(\mathbb{T})\right),
    \end{align*}
    which implies that $Y(t,\cdot)$ is a bi-Lipschtiz map for any $t\in[0,T]$. Consequently, we can define the inverse map as 
    \begin{equation}\label{flow map}
        x=X(t,y)\text{ such that }Y(t,X(t,y))=y.
    \end{equation}
    Denote
    \begin{align*}
        \mathcal{J}(t,y):=\partial_yX(t,y),\quad\mathcal{U}(t,y):=\mathfrak{u}(t,X(t,y)).
    \end{align*}
    Then by standard mollification procedure, we obtain
    \begin{equation}\label{equation_flow_map}
        \left\{
        \begin{aligned}
            &\partial_tX=\mathcal{U},\\
            &\partial_t\mathcal{J}=\partial_y\mathcal{U}.
        \end{aligned}
        \right.
    \end{equation}

    Since $\varrho$ is $\mathbb{T}-$periodic, we have
    \begin{align*}
        Y(t,x+2\pi)-Y(t,x)=\int_x^{x+2\pi}\varrho(t,z)dz=2\pi\Bar{\varrho}_0=:M,
    \end{align*}
    which combining with \eqref{flow map} leads that
    \begin{equation}\label{X_periodic}
        X(t,y+M)=X(t,y)+2\pi.
    \end{equation}
    It means that
    \begin{equation}\label{regularity_UJ}
        \left\{
        \begin{aligned}
            &\mathcal{U}\in L^{\infty}\left(0,T;L^2(\mathbb{T}_M)\right)\cap L^{2}\left(0,T;H^1(\mathbb{T}_M)\right),\\
            &\mathcal{J}\in H^1\left(0,T;L^2(\mathbb{T}_M)\right)\cap C\left([0,T];L^2(\mathbb{T}_M)\right),
        \end{aligned}
        \right.
    \end{equation}
    where $\mathbb{T}_M:=\mathbb{R}/(M\mathbb{Z})$.

    Now we reformulation the 1-D CNS \eqref{eq:1d-compressible-NS-constant-viscosity} as
    \begin{equation}\label{NS_lagrangian}
        \left\{
        \begin{aligned}
            &\partial_t\mathcal{J}=\partial_y\mathcal{U},\\
            &\partial_t\mathcal{U}=\partial_y\left(\frac{\partial_y\mathcal{U}}{\mathcal{J}}-p\left(\mathcal{J}^{-1}\right)\right),\\
            &\mathcal{J}(0,y)=\mathcal{J}_0(y):=\varrho_0^{-1}(X_0(y)),\\
            &\mathcal{U}(0,y)=\mathcal{U}_0(y):=\mathfrak{u}_0(X_0(y)),
        \end{aligned}
        \right.
    \end{equation}
    where $X_0(y):=X(0,y)$. Moreover, for any test functions $\xi\in C_c^{\infty}\left([0,T]\times\mathbb{T}_M\right)$, we have that \eqref{NS_lagrangian} make sense in the sense of distributional weak solutions due to \eqref{improve_weaksolution_u1u2} and \eqref{regularity_UJ}:
    \begin{align*}
   \int_0^T\int_{\mathbb{T}_M}\left(\mathcal{U}\partial_t\xi+\left(p\left(\mathcal{J}^{-1}\right)-\frac{\partial_y\mathcal{U}}{\mathcal{J}}\right)\partial_y\xi\right)dydt+\int_{\mathbb{T}_M}\mathcal{U}_0\xi(0,y)dy=0.
\end{align*}

    For $(\varrho_1,\mathfrak{m}_1)$ and $(\varrho_2,\mathfrak{m}_2)$, let
    \begin{align*}
        \mathcal{J}_i(t,y):=\varrho_i^{-1}(t,X_i(t,y)),\quad\mathcal{U}_i(t,y):=\mathfrak{u}_i(t,X_i(t,y)),\quad i=1,2.
    \end{align*}
    Plugging $\mathcal{J}_i$ and $\mathcal{U}_i$ into \eqref{NS_lagrangian} and integrating form $0$ to $t$ yields that
    \begin{equation}\label{energy_U1U2}
        \mathcal{U}_1-\mathcal{U}_2=\partial_y\left(\log\mathcal{J}_1-\log\mathcal{J}_2-\int_0^t\left(p\left(\mathcal{J}_1^{-1}\right)-p\left(\mathcal{J}_2^{-1}\right)\right)ds\right).
    \end{equation}
    Denote
    \begin{align*}
        W(t,y):=X_1(t,y)-X_2(t,y),\quad Q(t,y):=\int_0^t\left(p\left(\mathcal{J}_1^{-1}\right)-p\left(\mathcal{J}_2^{-1}\right)\right)ds.
    \end{align*}
   Then multiplying \eqref{energy_U1U2} by $W$ and using \eqref{equation_flow_map}, \eqref{regularity_UJ}, H\"older inequality and Young's inequality yields that
   \begin{equation}
    \begin{aligned}
           \frac{1}{2}\frac{d}{dt}\left\|W(t)\right\|_{L^2_y}^2
           &=-\int_0^M(\mathcal{J}_1-\mathcal{J}_2)(\log \mathcal{J}_1-\log \mathcal{J}_2)dy+\int_0^M(\mathcal{J}_1-\mathcal{J}_2)Qdy\\
           &\leq -C_1\left\|\mathcal{J}_1-\mathcal{J}_2\right\|_{L^2_y}^2+\frac{C_1}{2}\left\|\mathcal{J}_1-\mathcal{J}_2\right\|_{L^2_y}^2+CT\int_0^T\left\|\mathcal{J}_1-\mathcal{J}_2\right\|_{L^2_y}^2dt,
    \end{aligned}
   \end{equation}
 where we also use the fact that
   \begin{align*}
(\mathcal{J}_1-\mathcal{J}_2)(\log \mathcal{J}_1-\log \mathcal{J}_2)
\ge C_1|\mathcal{J}_1-\mathcal{J}_2|^2,
   \end{align*}
   and
   \begin{align*}
       \left|p\left(\mathcal{J}_1^{-1}\right)-p\left(\mathcal{J}_2^{-1}\right)\right|\leq \max_{\theta\in[C_1,C_2]}|p^{\prime}(\theta)|\left|\mathcal{J}_1^{-1}-\mathcal{J}_2^{-1}\right|\leq C\left|\mathcal{J}_1-\mathcal{J}_2\right|.
   \end{align*}
   Furthermore, using Gronwall's inequality and $W(0)=0$ we get
   \begin{align*}
       \left\|W(t)\right\|_{L^2_y}^2+C\int_0^t\left\|\mathcal{J}_1-\mathcal{J}_2\right\|_{L^2_y}^2ds=0,
   \end{align*}
   which implies that
   \begin{align*}       \mathcal{J}_1=\mathcal{J}_2,\quad\mathcal{U}_1=\mathcal{U}_2,\text{ a.e. in }(0,T)\times\mathbb{T}_M.
   \end{align*}
   This means in Eulerian coordinates, we have
   \begin{align*}
       \varrho_1=\varrho_2,\quad \mathfrak{m}_1=\mathfrak{m}_2, \text{ a.e. in }(0,T)\times\mathbb{T}.
   \end{align*}
\end{proof}

\noindent\textbf{Author Contributions.} Haobin Li, Peng Qu and Mingxin Zhang wrote the manuscript. All authors worked equally on producing the article.\\

\noindent{\bf Acknowledgment.} This work is supported by the National Natural Science Foundation of China. Haobin Li, Peng Qu and Mingxin Zhang thanks the support by NSFC (No. 62588101, 12431007). The authors would like to thank Professor Jinkai Li, Professor Huangyao Wen and Professor Boqiang Lv for their helpful discussions.\\

\noindent{\bf Conflict of interest.} The authors declare that they have no conflict of interest. \\

\noindent{\bf Data availability statement.} Data sharing is not applicable to this article as no datasets were generated or analysed during the current study.

\bibliographystyle{abbrv}  % 选择样式
\bibliography{Ref}  % 引用references.bib文件
\end{document}